\documentclass[]{amsart}

\usepackage{bbding}
\usepackage[dvips]{graphicx}
\usepackage{amsfonts,amssymb,amsmath,amsthm,amscd}
\allowdisplaybreaks
\usepackage{caption}
\usepackage{subcaption}
\usepackage{mathrsfs}
\usepackage{xcolor}
\usepackage{empheq}
\usepackage{adforn}
\usepackage{cancel}
\usepackage{xr}
\usepackage{mdframed}
\usepackage{tikz-cd}
\usepackage{tikz}
\usepackage{amsfonts}
\usepackage{mathdots}
\usepackage{pinlabel}

\usepackage{enumerate}
\usepackage{lmodern}
\usepackage{mdframed}
\usepackage{stmaryrd}
\usepackage{blindtext}
\usepackage{leftidx}
\usepackage{easytable}
\usepackage{enumitem}
\usepackage{marginnote} % for better margin notes
\usepackage{easyReview}

\usepackage{tgpagella}
\usepackage[T1]{fontenc}

\usepackage[marginparwidth=2.5cm]{geometry}
\definecolor{navie}{RGB}{0, 70, 140}

\usepackage[backref=page]{hyperref}
\usepackage{xcolor}
\hypersetup{
	colorlinks,
	linkcolor={red!60!black},
	citecolor={navie},
	urlcolor={navie}
}
\PassOptionsToPackage{linktocpage}{hyperref}

\makeatletter
\newtheorem*{rep@theorem}{\rep@title}
\newcommand{\newreptheorem}[2]{%
	\newenvironment{rep#1}[1]{%
		\def\rep@title{#2 \ref{##1}}%
		\begin{rep@theorem}}%
		{\end{rep@theorem}}}
\makeatother

\makeatletter
\newtheorem*{rep@cor}{\rep@title}
\newcommand{\newrepcor}[2]{%
	\newenvironment{rep#1}[1]{%
		\def\rep@title{#2 \ref{##1}}%
		\begin{rep@cor}}%
		{\end{rep@cor}}}
\makeatother

\makeatletter
\newtheorem*{rep@prop}{\rep@title}
\newcommand{\newrepprop}[2]{%
	\newenvironment{rep#1}[1]{%
		\def\rep@title{#2 \ref{##1}}%
		\begin{rep@prop}}%
		{\end{rep@prop}}}
\makeatother
\newtheorem{corollary}{Corollary}[section]

\newtheorem{theorem}[corollary]{Theorem}

\newtheorem{proposition}[corollary]{Proposition}

\newrepcor{cor}{Corollary}
\newreptheorem{theorem}{Theorem}
\newrepprop{prop}{Proposition}

\newtheorem*{theorem*}{Main Theorem}
\newtheorem*{proposition*}{Proposition}
\newtheorem{lemma}[corollary]{Lemma}

\theoremstyle{definition}

\newtheorem*{remark*}{Remark}
\newtheorem{definition}[corollary]{Definition}
\newtheorem*{definition*}{Definition}
 
\newtheorem{remark}[corollary]{Remark}

\theoremstyle{remark} 
\numberwithin{equation}{section}
\numberwithin{figure}{section}

\renewcommand{\matrix}[1]{\begin{pmatrix}#1\end{pmatrix}}

\newcommand{\ve}[1]{{\boldsymbol{#1}}}
\newcommand{\R}{\mathbb{R}}

\renewcommand{\root}{\mathrm{root}}

\newcommand{\nc}{\mathsf{nc}}

\newcommand{\E}[1]{\mathsf{E}_{#1}}
\renewcommand{\OE}[1]{\overrightarrow{\mathsf{E}}_{#1}}
\newcommand{\V}[1]{\mathsf{V}_{#1}}
\newcommand{\F}[1]{\mathsf{F}_{#1}}

\newcommand{\pa}{\partial}

\begin{document}

\title{On the asymptotic enumeration of simple perfect squared rectangles} 

\author{Xin Nie}
\address{
	Shing-Tung Yau Center and School of Mathematics, Southeast University, Nanjing 210096, China}
\email{nie.hsin@gmail.com}
\thanks{The author is supported by the NSFC grant 12471071.}

\begin{abstract}	
We show that the number of simple perfect squared rectangles of order $n$ is bounded from above by a constant times $\rho^n$ for some $\rho<4$. This disproves a conjecture of Tutte (\emph{A Census of Planar Maps}, Canad.\ J.\ Math.\ 15 (1963), 249-271). The proof combines the submap density theorem of Bender, Gao and Richmond with the observation that certain map patches always give rise to imperfect local configurations of squares, and hence cannot be contained in the $3$-connected planar map derived from a simple perfect squared rectangle.
\end{abstract}

\maketitle

%\setcounter{tocdepth}{1}
%\tableofcontents

\section{Introduction}\label{sec_1}
\begin{figure}[ht]
	\centering
	\includegraphics[width=1.02\textwidth]{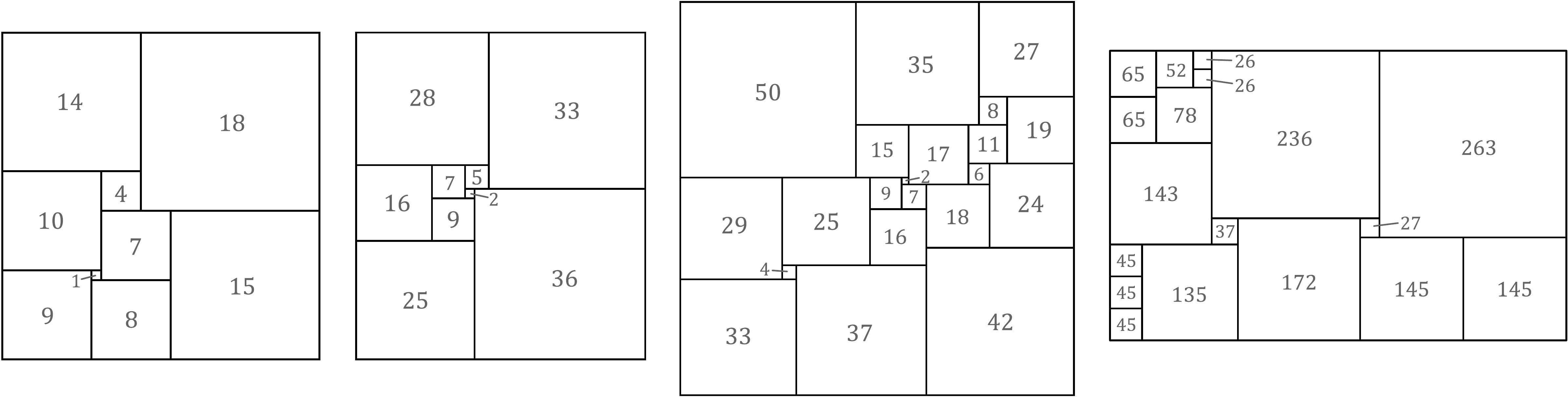}
	\caption{Four examples of squared rectangles. The numbers are the side lengths of the squares, scaled to make every length an integer. The first two examples are the simple perfect squared rectangles of least order (order $9$); the third is the simple perfect squared \emph{square} of least order  (order $21$); the last example is neither perfect nor simple.}
	\label{fig_classicalexamples}
\end{figure}

A \emph{squared rectangle} is a rectangle in the plane endowed with a tiling by finitely many squares. The number of squares is called the \emph{order}. A 
squared rectangle is said to be
\begin{itemize}
 \item 
  \emph{perfect} if its squares are all distinct in size;
 \item
  \emph{simple} if it does not contain a smaller squared rectangle of order at least $2$.
\end{itemize} 
 See Figure \ref{fig_classicalexamples} for examples and 
\cite{AndersonSquaringNet, Gambini1999Carres} for historical background.

\begin{figure}[ht]
	\centering
	\includegraphics[width=0.87\textwidth]{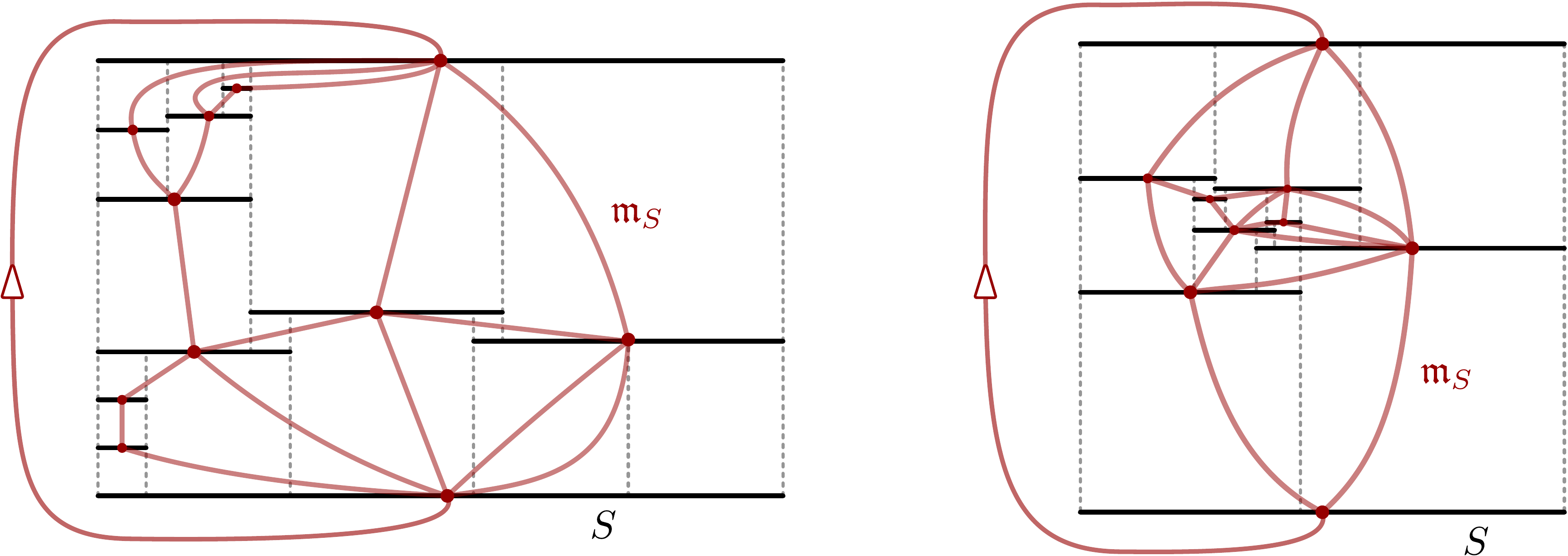}
	\caption{Examples of $\frak{m}_S$. The root edge is marked by a small triangle. }
	\label{fig_derivedmap}
\end{figure}

As observed by Dehn \cite{Dehn1903Zerlegung}, any squared rectangle $S$ can be interpreted as a planar electrical network, where each square corresponds to a wire with resistance $1$ and each maximal horizontal line segment contained in the tile boundaries corresponds to a node. Following \cite{BrooksSmithStoneTutte1940Dissection}, we view this network as a planar map, add to it an additional oriented edge going from the bottom vertex to the top vertex, root the new map at this edge, and refer to the resulting rooted planar map $\frak{m}_S$ as the map \emph{derived from} $S$. See Figure \ref{fig_derivedmap}.

If a squared rectangle is simple, its derived planar map is $3$-connected. In the seminal work \cite{Tutte1963Census}, Tutte established enumeration formulas for various classes of planar maps, among which
\begin{equation}\label{eqn_cn}
c_n:=\big|\big\{\text{rooted $3$-connected planar maps with $n$ edges}\big\}\big| \sim \frac{2n^{-5/2}4^n}{243\sqrt{\pi}}\ \text{ as }n\to\infty.
\end{equation}
Based on the conjecture (later proved in \cite{RichmondWormald1995Asymmetric}) that almost all $3$-connected maps are unsymmetrical and the ``experience'' that an  unsymmetrical map likely gives rise to a simple perfect squared rectangle,
Tutte conjectured in \cite[\S 9]{Tutte1963Census} that 
\begin{equation}\label{eqn_Tutteconjecture}
p_n:=\big|\big\{\text{simple perfect squared rectangles of order $n$}\big\}\big|\sim \frac{c_{n+1}}{2^3}\left(\sim \frac{n^{-5/2}4^n}{243\sqrt{\pi}}\right)\ \text{ as }n\to\infty,
\end{equation}
where squared rectangles are considered up to similarity transformations, including reflections (i.e., taking mirror image). The three $2$'s in the denominator $2^3$ come from the operations of reflection, reversing the root edge, and taking the dual, respectively, for a rooted planar map, which correspond to the operations of reflection, $180^\circ$-rotation, and $90^\circ$-rotation for a squared rectangle.
%\begin{quote}
%\emph{Experience suggests that an unsymmetrical c-net nearly
%always gives rise to n simple perfect rectangles of order $n-1$. As such a
%rectangle can be obtained from two (dual) c-nets, we can now conjecture
%with some confidence that the number of simple perfect rectangles of order $n$
%is asymptotically $\dfrac{n^{-5/2}4^n}{243\sqrt{\pi}}$.}
%\end{quote}

\begin{figure}[ht]
	\centering
	\includegraphics[width=1\textwidth]{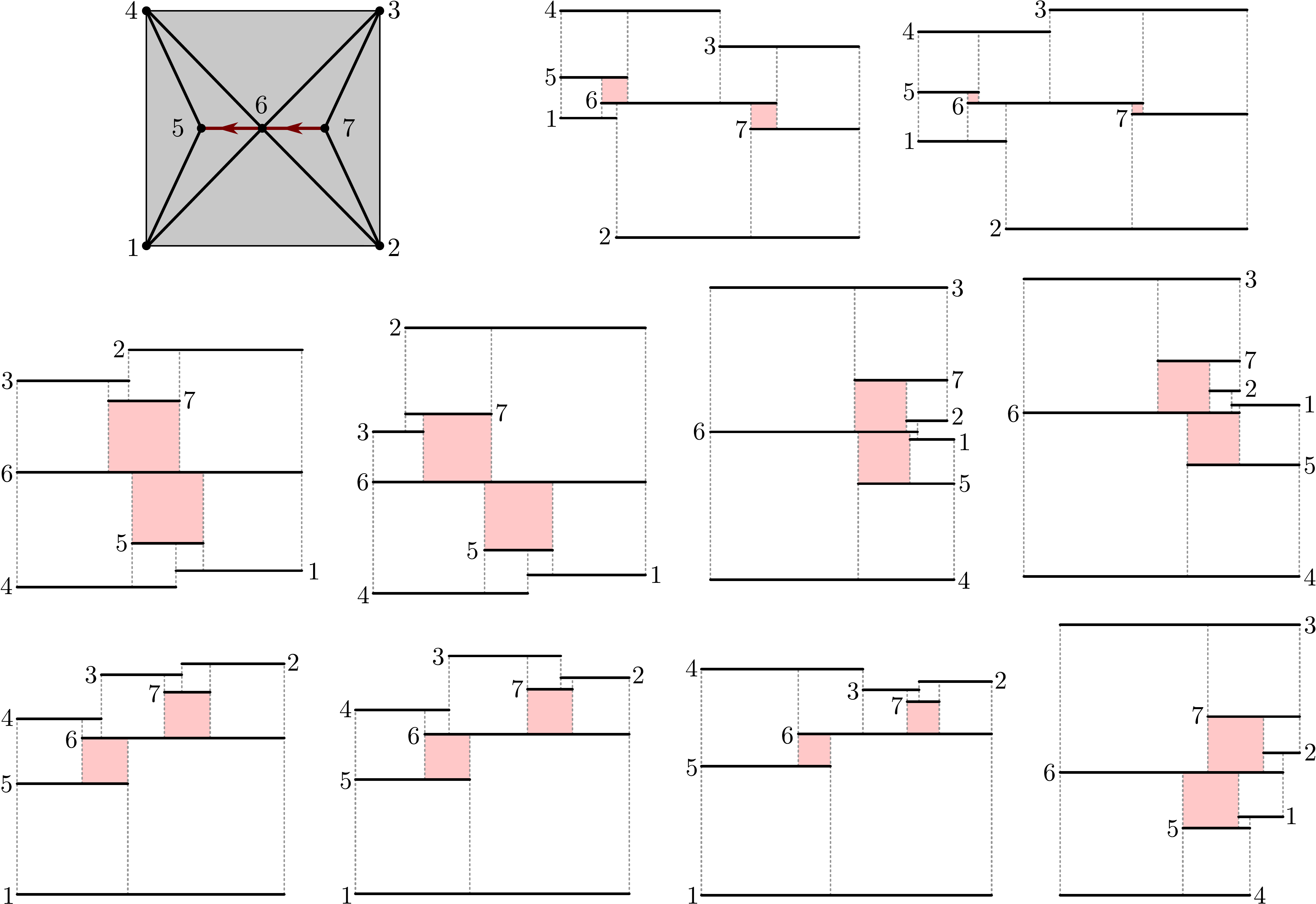}
	\caption{
		The smallest imperfect patch (upper left; the two equal-current directed edges are marked) and the configurations of squares given by some choices of electric potentials at the boundary vertices $1$, $2$, $3$ and $4$ (corresponding to the heights of the horizontal lines $1$, $2$, $3$ and $4$). 
%		Each vertex of the patch corresponds to a horizontal line segment in the configuration, and each interior edge corresponds to a square. The heights of the horizontal  segments $1$, $2$, $3$ and $4$ determine the configuration. 
		The two colored squares are equal in size, regardless of the choice.}
	\label{fig_configurationAintro}
\end{figure}

Previous computer searches for simple perfect squared rectangles give the value of $p_n$ up to $n=26$ (see \cite[A002839]{OEIS2026}) and only provide weak evidence for Tutte's conjecture. 
The goal of this paper is to show the following result, which disproves the conjecture:
\begin{theorem}\label{thm_intro}
There exists a constant $\rho<4$ such that 
$p_n=O(\rho^n)$ as $n\to\infty$.
\end{theorem}
The proof consists of two ingredients. The first is the existence of $3$-connected disk maps with 
the following property: the map contains two directed edges through which the electric currents induced by any electric potential on the boundary vertices are the same. Such a disk map will be called an \emph{imperfect patch}. If the derived planar map $\frak{m}_S$ of a squared rectangle $S$ contains an imperfect patch $\frak{p}$ with $k$ interior edges, and the root edge of $\frak{m}_S$ lies outside or on the boundary of $\frak{p}$, then $\frak{p}$ corresponds to a configuration formed by $k$ squares in $S$, two of which are equal in size (see Figure \ref{fig_configurationAintro}). $S$ being perfect implies that this cannot happen.

The second ingredient is the submap density theorem of Bender, Gao and Richmond \cite{BenderGaoRichmond1992Submaps} (we take the name ``submap density'' from the more general result \cite{BenderCanfieldGaoRichmond1997Submap}). It implies that the number of rooted $3$-connected maps with $n$ edges which contain at most $\varepsilon n$ disjoint copies of a given $3$-connected disk map $\frak{p}$ is $O(\rho^n)$, where $\varepsilon>0$ and $\rho<4$ depend on $\frak{p}$ (see Theorem \ref{thm_BGR}).

To summarize, while Tutte's conjecture \eqref{eqn_Tutteconjecture} can be formulated as stating that a uniformly random rooted $3$-connected planar map with $n$ edges has a high probability (tending to $1$ as $n\to \infty$) of yielding a simple perfect squared rectangle, our point is that since this probability is bounded from above by the probability of not containing any imperfect patch (in such a way that the root edge lies outside or on the boundary of the patch), it actually tends to $0$ by the submap density theorem. We remark that:
\begin{itemize}[leftmargin=1cm]
%\item Merely bounding the probability from above by a constant less than $1$, which already disproves Tutte's conjecture, is easier and does not need the submap density theorem. See Remark \ref{rk_simplerresult}. 
\item
Although the examples of imperfect patches that we find are all disk maps with some symmetry, the property that they contain equal-current edges does not follow from the symmetry, as the currents are induced by unsymmetrical potentials. Therefore, the existence of imperfect patches is not obvious and explains why the aforementioned ``experience'', as put by Tutte, is false.
\item 
Our argument only uses the fact that if $S$ is perfect, then $\frak{m}_S$ cannot contain imperfect patches of \emph{one} given type, and disregards the stronger fact that there actually exist infinitely many different types of imperfect patches and $\frak{m}_S$ cannot contain any of them. It is an intriguing question whether the latter yields an estimate of $p_n$ stronger than $O(\rho^n)$, $\rho<4$.
\end{itemize}

%The result can be generalized to squared cylinders and restricted classes of derived maps such triangulations (see \S \ref{sec_generalization}). 

Another intriguing related question is the one raised by Addario-Berry and Leavitt \cite[\S 6 (9)]{AddarioBerryLeavitt2016}: whether a uniformly random rooted $3$-connected planar map with $n$ edges has high probability of yielding a squared rectangle which is \emph{non-crossing}, in the sense that no $4$ squares share a vertex? The above argument cannot be adapted to show that this probability tends to $0$ because, unlike the existence of imperfect patches, there does not exist any ``crossing patch'' by Tutte embedding theorem; see \S \ref{sec_open}.

The rest of the paper is organized as follows. In \S \ref{sec_submapdensity}, we introduce some definitions and notation concerning planar maps and review the Bender-Gao-Richmond submap density theorem. In \S \ref{sec_relation}, we review the relation between squared rectangles and planar maps. The proof of Theorem \ref{thm_intro} is presented in \S \ref{sec_proof}. Finally, some open problems are discussed in \S \ref{sec_open}.

%\subsection*{Statement on the use of AI} The strategy of proof is worked out under the assistance of ChatGPT 5.6 Sol. The author independently verified all the mathematical content produced by the model, made substantial corrections and simplifications in its arguments, and wrote the entire exposition. The author takes full responsibility for the correctness of the paper.

\subsection*{Acknowledgments} The author is grateful to Puchun Zhou for helpful conversations that brought this topic to his attention. 

\subsection*{AI usage disclosure}
Throughout this work, AI tools were used only for spell-checking, literature searches, and assistance with programming.

\section{Submap density theorem}\label{sec_submapdensity}
%In this section, we introduce some definitions and notation concerning planar maps and review the submap density theorem of Bender, Gao and Richmond \cite{BenderGaoRichmond1992Submaps}.

A \emph{planar map} is a finite cellular decomposition of the $2$-sphere, considered up to orientation-preserving homeomorphisms of the sphere. Its $0$-cells, $1$-cells and  $2$-cells are referred to as vertices, edges and faces, respectively. A planar map is said to be \emph{rooted} if an oriented edge has been chosen. This edge is called the \emph{root edge} and is marked by a small triangle in the figures, which also indicates its orientation.

\begin{figure}[ht]
	\centering
	\includegraphics[width=0.95\textwidth]{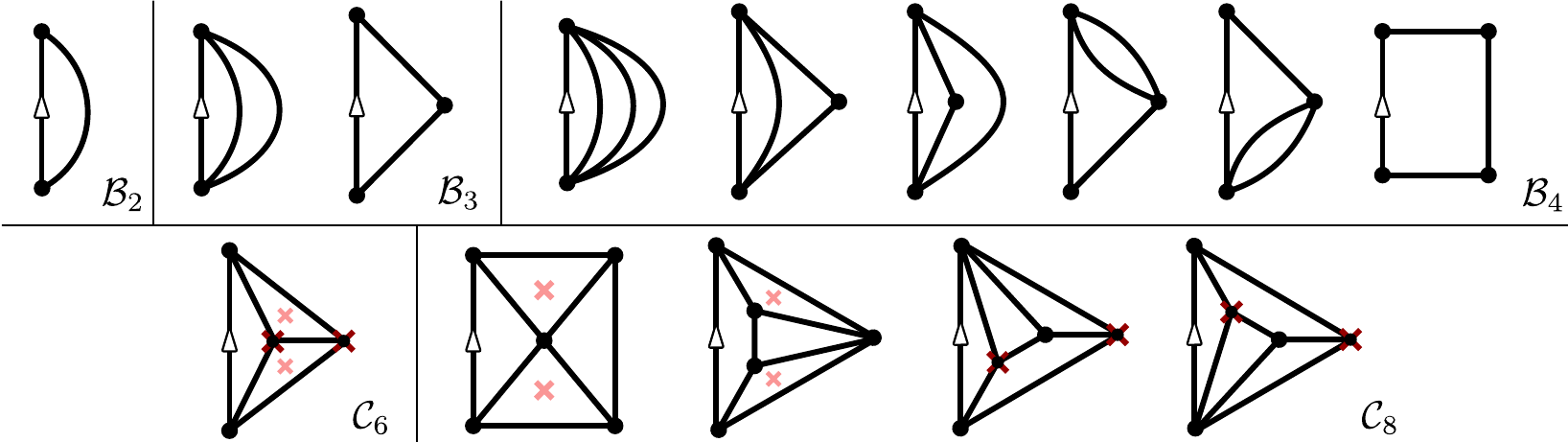}
	\caption{All elements of $\mathcal{B}$ with at most $4$ edges and all elements of $\mathcal{C}$ with at most $8$ edges.
	(The cross marks indicate pairs of vertices or faces where the function $h_\frak{m}$ or $h^*_\frak{m}$ defined in the next section has the same value; cf.\ Proposition \ref{prop_crossing} and Figure \ref{fig_smallsquaredrectangles}.)}
	\label{fig_smallmaps}
\end{figure}

We use Tutte's definition \cite{Tutte1961Theory} of connectedness: a graph is said to be \emph{$k$-connected} if it has girth at least $k$ and cannot be made disconnected by deleting $k-1$ or less vertices (along with the edges issuing from those vertices).
The $k$-connectedness of a planar map is defined in terms of its $1$-skeleton. 
Let
\begin{itemize}
	\item $\mathcal{B}$ denote the sets of rooted $2$-connected planar maps with at least $2$ edges.
	\item $\mathcal{C}$ denote the set of rooted $3$-connected planar maps with at least $4$ edges.
\end{itemize}
The purpose of the assumptions on numbers of edges is to exclude the edgeless map $\, \bullet\,$ and the one-edged map \raisebox{1pt}{\includegraphics[width=0.58cm]{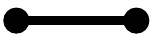}} from $\mathcal{B}$ and $\mathcal{C}$, and to exclude the triangle map \raisebox{-2pt}{\includegraphics[width=0.56cm]{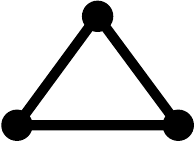}} from $\mathcal{C}$.
Let $\mathcal{B}_n\subset\mathcal{B}$ and $\mathcal{C}_n\subset\mathcal{C}$ be the subsets formed by maps with $n$ edges (see Figure \ref{fig_smallmaps}), and let $b_n:=|\mathcal{B}_n|$ and $c_n:=|\mathcal{C}_n|$ be their cardinals. The sequences $(b_n)$ and $(c_n)$ are A000139
%\footnote{A000139 is the number of rooted \emph{non-separable} planar maps, whose only difference with our $2$-connected maps is that the former include the two one-edges maps \includegraphics[width=0.58cm]{one-edged1.pdf} and \raisebox{-1.5pt}{\includegraphics[width=0.75cm]{one-edged2.pdf}} .} 
and A000287 in the OEIS \cite{OEIS2026}, whose first few terms are
$$
b_n=1,2,6,22,91,\cdots\ \text{ for }n=2,3,4,5,6,\cdots,\qquad
c_n=0,0,1,0,4,6,24,\cdots\ \text{ for }n=4,5,6,7,8,9,10,\cdots.
$$
Tutte \cite{Tutte1963Census} showed that $b_n=\frac{2(3n-3)!}{n!(2n-1)!}$ and established the asymptotic formula \eqref{eqn_cn} for $c_n$.
%(see \cite[Eq.(8.17)]{Tutte1963Census}) 
%\begin{figure}[ht]
%	\centering
%	\includegraphics[width=0.9\textwidth]{twoconnectedmaps.pdf}
%	\caption{All \emph{unrooted} $2$-connected maps with at most $5$ edges.}
%	\label{fig_twoconnectedmaps}
%\end{figure}

%\begin{itemize}[leftmargin=1cm]
%	\item Let $\mathcal{C}_n$ be the set of all rooted $3$-connected maps with $n$ edges and $c_n:=|\mathcal{C}_n|$ be its cardinal, which is given asymptotically by \eqref{eqn_cn} (see \cite[Eq.(8.17)]{Tutte1963Census}).

Given a planar map $\frak{m}$, we let $\V{\frak{m}}$, $\E{\frak{m}}$ and $\E{\frak{m}}$ denote its set of vertices, edges and faces, respectively. If $\frak{m}$ is $3$-connected, then each vertex or face has degree at least $3$, hence we have  
	$3|\V{\frak{m}}|,3|\F{\frak{m}}|\leq 2|\E{\frak{m}}|$.
	Combining with the Euler relation $|\V{\frak{m}}|-|\E{\frak{m}}|+|\F{\frak{m}}|=2$, we get
	\begin{equation}\label{eqn_faceedgeinequality}
	\frac{1}{3}|\E{\frak{m}}|+2\leq |\F{\frak{m}}|\leq \frac{2}{3}|\E{\frak{m}}|\quad \text{ for }\frak{m}\in\mathcal{C}.
	\end{equation}

	In accordance with the index $n$ in the notation $\mathcal{B}_n$ and $\mathcal{C}_n$, we also denote the number of edges by 
	$$
	n(\frak{m}):=|\E{\frak{m}}|.
	$$
The generating series of the set $\mathcal{C}$ of $3$-connected maps is defined as
	$$
	C(x):=\sum_{\frak{m}\in\mathcal{C}}x^{n(\frak{m})}=\sum_{n\geq0}c_nx^n.
	$$

%, and $\mathcal{C}:=\bigcup_{n\geq0}\mathcal{C}_n$ denote the set of all $3$-connected maps. 
A \emph{disk map} is a finite cellular decomposition of a closed disk. A planar map $\frak{m}$ is said to \emph{contain} a disk map $\frak{p}$ (as a submap) if there is a cellular embedding of $\frak{p}$ into $\frak{m}$. A collection of disk submaps of $\frak{m}$ are said to be \emph{disjoint} if no two of them share a face, although they are allowed to share boundary vertices or edges.

\begin{theorem}[\cite{BenderGaoRichmond1992Submaps}]\label{thm_BGR}
Given a $3$-connected disk map $\frak{p}$, the exists $\varepsilon>0$ and $0<\rho<4$ such that 
$$
\hat{c}_n:=\big|\big\{\frak{m}\in\mathcal{C}_n\,\big|\,\text{$\frak{m}$ contains at most $\varepsilon n$ disjoint copies of $\frak{p}$} \big\}\big| =O(\rho^n)\ \text{ as }n\to\infty.
$$
\end{theorem}
The original statement \cite[Theorem 2]{BenderGaoRichmond1992Submaps} is much more general. For completeness, we present below a streamlined proof for this specific statement. 
\begin{proof}
Let $\widehat{\mathcal{C}}_n$ denote the set of maps in the required statement, where we leave $\varepsilon$ to be determined, and consider the generating series of $\widehat{\mathcal{C}}:=\bigcup_{n\geq0}\widehat{\mathcal{C}}_n$:
$$
\widehat{C}(x):=\sum_{\frak{m}\in\widehat{\mathcal{C}}}x^{n(\frak{m})}=\sum_{n\geq0}\hat{c}_nx^n.
$$ 
Given a power series $A(x)=\sum_{n\geq0}a_nx^n$ with nonnegative coefficients, let
$$
r(A)=\Big(\limsup_{n\to\infty}a_n^{1/n}\Big)^{-1}=\sup\big\{x\,\big|\,x\geq0, \,A(x)<+\infty\big\}.
$$	
denote its radius of convergence.  We have $r(C)=1/4\leq r(\widehat{C})$ by \eqref{eqn_cn} and the fact that $c_n\geq \hat{c}_n$, so the required statement is equivalent to the strict inequality
\begin{equation}\label{eqn_proofBG1}
	r(C)<r(\widehat{C}).
\end{equation}
We shall prove this through the following steps.
		
\vspace{2pt}		

\emph{Step 1. Reduce to the case where $\frak{p}$ has three boundary vertices and does not have rotational symmetry.}

Once the statement of the theorem is proved with $\frak{p}$ replaced by a larger $3$-connected disk map $\tilde{\frak{p}}$ containing $\frak{p}$, the origin statement follows because ``$\frak{m}$ contains at most $\varepsilon n$ disjoint copies of $\frak{p}$''  implies ``$\frak{m}$ contains at most $\varepsilon n$ disjoint copies of $\tilde{\frak{p}}\,$''. Therefore, by enlarging $\frak{p}$, we may assume that 
\begin{itemize}
	\item $\frak{p}$ has exactly three boundary vertices;
	\item $\frak{p}$ does not have any rotational symmetry, in the sense that an orientation-preserving cellular homeomorphism $\frak{p}\to \frak{p}$ always fixes every cell.
\end{itemize}
There is a variety of ways to achieve this; see Figure \ref{fig_enlarging} for example.
\begin{figure}[ht]
	\centering
	\includegraphics[width=0.27\textwidth]{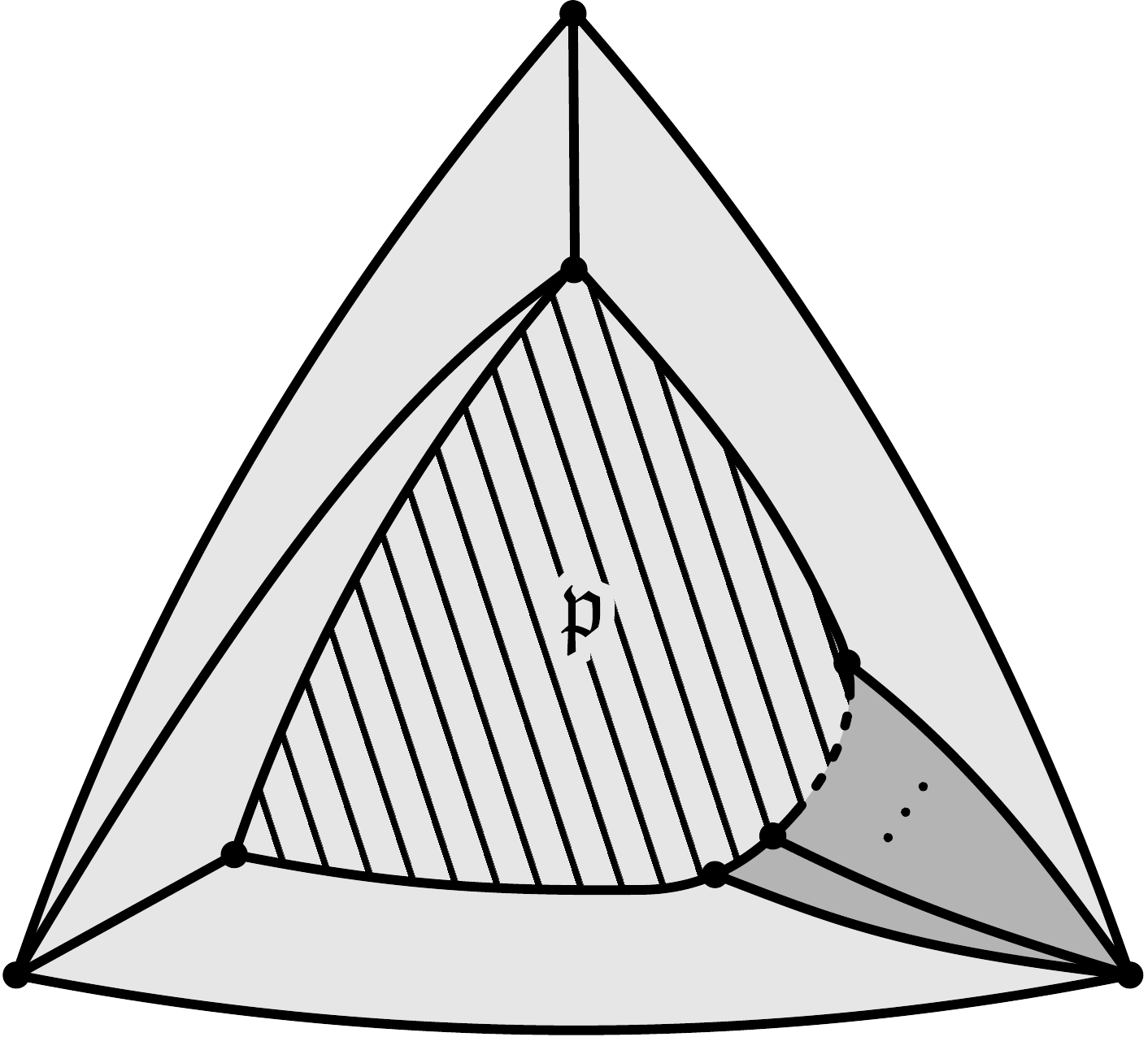}
	\caption{A way of enlarging a $3$-connected disk map $\frak{p}$ to one with three boundary vertices and without rotational symmetry. By the $3$-connectedness, $\frak{p}$ has at least three boundary vertices. All but two of them are connected to the lower right vertex of the outer triangle.}
	\label{fig_enlarging}
\end{figure}

The advantage of assuming that $\frak{p}$ has three boundary vertices lies in the fact that in this case, any two different copies of $\frak{p}$ contained in a $3$-connected planar map $\frak{m}$ with $n(\frak{m})\geq 2n(\frak{p})-3$ must be disjoint (recall that $n(\cdot)$ denotes the number of edges). Indeed, Figure \ref{fig_threecycle} shows all possible situations of a $3$-cycle in $\frak{m}$ with respect to a copy of $\frak{p}$. If the $3$-cycle bounds a different copy of $\frak{p}$, the latter must be the interior (resp.\ exterior) part of the $3$-cycle in the first three (resp.\ last four) cases of the figure. It follows that either $n(\frak{m})< 2n(\frak{p})-3$ or the two copies are disjoint. 
\begin{figure}[ht]
	\centering
	\includegraphics[width=0.9\textwidth]{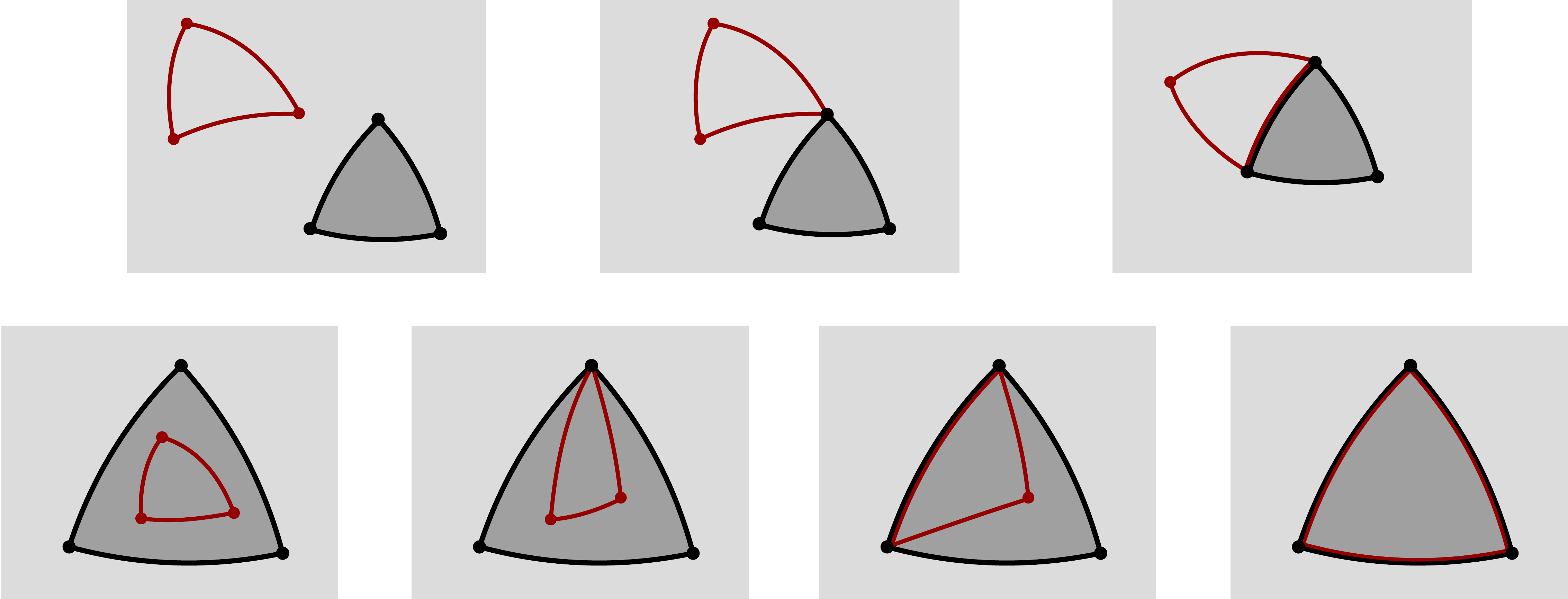}
	\caption{All possible configurations in a $3$-connected planar map formed by a $3$-cycle and a disk submap with three boundary vertices.}
	\label{fig_threecycle}
\end{figure}

We shall choose a boundary edge of $\frak{p}$ as its root edge. Thus, the assumptions on $\frak{p}$ allow us to unambiguously identify all the copies of $\frak{p}$, which are always disjoint, in any $3$-connected planar map with at least $2n(\frak{p})-3$ edge, and to uniquely identify the root edge of each copy.

\vspace{2pt}	

\emph{Step 2. Study the generating series for maps given by filling copies of $\frak{p}$ into a map in $\widehat{\mathcal{C}}$, with filling locations recorded.}

For every rooted $3$-connected map $\frak{m}\in\mathcal{C}$ and every face $f\in\F{\frak{m}}$, we choose an edge of $f$ and a vertex of $f$ not incident to that edge as the ``distinguished side'' and ``distinguished corner'' of $f$, respectively. With this choice fixed, we can construct a new rooted $3$-connected map $\frak{m}'$ from any $\frak{m}\in\mathcal{C}$ and any set of faces $F\subset \F{\frak{m}}$ by ``filling a copy of $\frak{p}$ into each face in $F$'' in the way illustrated by Figure \ref{fig_filling}.
\begin{figure}[ht]
	\centering
	\includegraphics[width=0.96\textwidth]{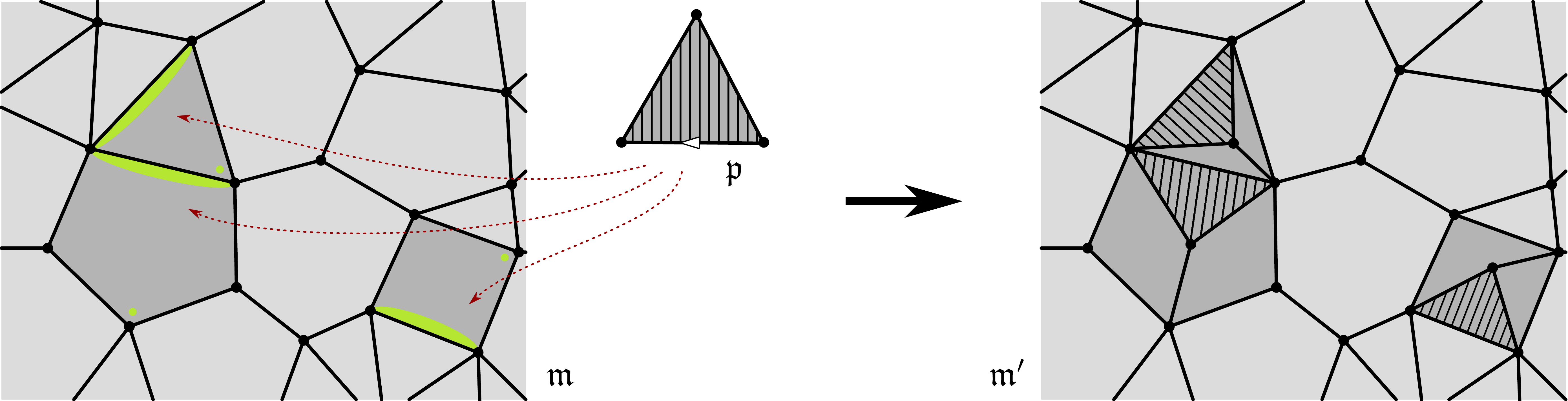}
	\caption{Filling copies of $\frak{p}$ into a given set $F$ of faces of $\frak{m}$: the distinguished side of each face $f\in F$ is identified with the root edge of $\frak{p}$, while the distinguished corner is connected by an edge to the boundary vertex of $\frak{p}$ opposite to the root edge.}
	\label{fig_filling}
\end{figure}

We apply this filling operation to the elements of $\widehat{\mathcal{C}}$ and view
$$
\mathcal{G}:=\big\{(\frak{m},F)\,\big|\,\frak{m}\in\widehat{\mathcal{C}},\,F\subset \F{\frak{m}}\big\}
$$
as the set of all the resulting planar maps, with filling locations recorded. Let $G(x)$ denote the generating series of this set by the number of edges after filling. Since filling a face introduces $n(\frak{p})$ new edges, we have
\begin{align*}
G(x)&:=\sum_{\frak{m}\in\widehat{\mathcal{C}}}x^{n(\frak{m})}\sum_{F\subset\F{\frak{m}}}x^{|F|n(\frak{p})}=\sum_{\frak{m}\in\widehat{\mathcal{C}}}x^{n(\frak{m})}\big(1+x^{n(\frak{p})}\big)^{|\F{\frak{m}}|}\\
&\geq \sum_{\frak{m}\in\widehat{\mathcal{C}}}x^{n(\frak{m})}\big(1+x^{n(\frak{p})}\big)^{\lfloor n(\frak{m})/3\rfloor}=\sum_{n\geq 0}\hat{c}_nx^n(1+x^{n(\frak{p})})^{\lfloor n/3\rfloor}=:G_0(x)
\end{align*}
where the last ``$=$'' in the first line is the binomial expansion; the ``$\geq$'' holds for $x\geq0$ and follows from \eqref{eqn_faceedgeinequality}. 

By splitting $G_0(x)$ into three series, according to the mod $3$ residue of $n$, and applying the composition law for radii of convergence (see \cite[Lemma 2]{BenderGaoRichmond1992Submaps} or \cite[\S VI.9, supercritical case]{FlajoletSedgewick2009}), we may deduce from the above definition of $G_0(x)$ that 
% is obtained by replacing each $x^n$ in $\widehat{C}(x)=\sum_{n\geq0}\hat{c}_nx^n$ with $x^n(1+x^{n(\frak{p})})^{\lfloor n/3\rfloor}$. 
$$
r(\widehat{C})^3=r(G_0)^3\big(1+r(G_0)^{n(\frak{p})}\big)
$$
(see \cite[Lemma 3]{BenderGaoRichmond1992Submaps} for details).
Since $r(\widehat{C})\geq 1/4>0$ and hence $r(G_0)>0$, it follows that
\begin{equation}\label{eqn_proofBG3}
r(\widehat{C})>r(G_0)\geq r(G).
\end{equation}

\emph{Step 3. Estimate the number of fillings yielding the same $3$-connected map.} 

The filling operation produces an element of $\mathcal{C}$ from an element of $\mathcal{G}$, giving a map $\mathcal{G}\to\mathcal{C}$ sending $\mathcal{G}_n\subset\mathcal{G}$ to $\mathcal{C}_n$ ($n$ counts the number of edges after filling). If this map was injective, we would have $r(G)\geq r(C)$, which implies the required inequality \eqref{eqn_proofBG1} by virtue of \eqref{eqn_proofBG3}. It is however not the case, as a $3$-connected map can result from filling in different ways. Nevertheless, we can control the total number of ways as follows.
%by virtue of the assumption that every $\frak{m}\in\widehat{\mathcal{C}}_n$ contains at most $\varepsilon n$ disjoint copies of $\frak{p}$. 
If $\frak{m}'\in\mathcal{C}_n$ contains $p$ copies of $\frak{p}$ (which must be disjoint as explained in Step 1), in order to determine a preimage $(\frak{m},F)$ of $\frak{m}'$ in $\mathcal{G}$, we only need to know which copies come from filling, or equivalently, which copies are originally contained in $\frak{m}$. Since $p$ is no more than the number $n$ of edges and $\frak{m}$  contains at most $\varepsilon n$ copies of $\frak{p}$, we have
$$
\mu_n:=\big|\,\text{preimage of $\frak{m}\in\mathcal{C}_n$ in $\mathcal{G}_n$}\big|\leq\sum_{0\leq k\leq \varepsilon n}\binom{n}{k}\leq n\binom{n}{\lfloor\varepsilon n\rfloor}\leq 
\frac{n\cdot n^{\varepsilon n}}{\lfloor\varepsilon n\rfloor!}
\leq M\sqrt{n}\left(\frac{e}{\varepsilon}\right)^{\varepsilon n}
$$
for a universal constant $M>0$, where the last ``$\leq$'' uses the Stirling approximation. By definition of $\mu_n$, we have $g_n:=|\mathcal{G}_n|\leq \mu_nc_n$, and it follows that
$$
r(G)=\Big(\limsup_{n\to\infty}g_n^{1/n}\Big)^{-1}\geq \left(\frac{\varepsilon}{e}\right)^\varepsilon\Big(\limsup_{n\to\infty}\big(M\sqrt{n}\big)^{1/n}c_n\Big)^{-1}=\left(\frac{\varepsilon}{e}\right)^\varepsilon r(C),
$$
or equivalently, $r(C)\leq (e/\varepsilon)^\varepsilon r(G)$.
Therefore, the required inequality \eqref{eqn_proofBG1} holds once we take $\varepsilon>0$ small enough such that 
$(e/\varepsilon)^\varepsilon<r(\widehat{C})/r(G)$, which is possible because $(e/\varepsilon)^\varepsilon\to1^+$ as $\varepsilon\to0^+$ and $r(\widehat{C})/r(G)>1$ by \eqref{eqn_proofBG3}.
\end{proof}

\section{Relation between squared rectangles and planar maps}\label{sec_relation}

This section elaborates on the relation between squared rectangles and planar maps. We give here a more thorough exposition than that in the literature, and we do not use the formalism of electrical networks, which interprets a harmonic function and its gradient as electric potential and current, respectively. Most of the results here are essentially due to Brooks, Smith, Stone and Tutte \cite{BrooksSmithStoneTutte1940Dissection}.

In what follows, we view a squared rectangle as a subset of $\R^2$ formed by a rectangle, with horizontal and vertical sides, and a collection of horizontal and vertical line segments in the rectangle whose complement is a disjoint union of open squares. 
Whenever we talk about a ``square'', a connected component of this complement is understood. A square $s$ is said to \emph{join} two horizontal line segments $I_1$ and $I_2$ if the top and bottom sides of $s$ are contained in $I_1$ and $I_2$, respectively, disregarding the order. In this case, we also say that the square $s$ \emph{issues from} the horizontal segment $I_1$ or $I_2$.

Unlike in the introduction, we henceforth consider two squared rectangles to be the same only when they differ by translation and dilation. Let 
$$\mathcal{S}=\bigcup_{n\geq1}\mathcal{S}_n$$ 
denote the set of all squared rectangles in this sense, where $\mathcal{S}_n$ consists of squared rectangles with $n$ squares. Under this convention, the number $p_n$ in Tutte's conjecture \eqref{eqn_Tutteconjecture} does not directly count simple and perfect elements of $\mathcal{S}_n$, but rather the \emph{equivalence classes} of such elements under the equivalent relation induced by reflection, $180^\circ$-rotation, and $90^\circ$-rotation. Nevertheless, we have 
\begin{equation}\label{eqn_ps}
p_n\leq \big|\big\{S\in\mathcal{S}_n\,\big|\,\text{$S$ is simple and perfect}\,\big\}\big|\leq 8p_n,
\end{equation}
since each equivalence class consists of at most $2^3=8$ elements. We expect the second ``$\leq$'' to be an asymptotic equivalence ``$\sim$'' (as $n\to\infty$), but we will only use the first ``$\leq$''.

\begin{figure}[ht]
	\centering
	\includegraphics[width=0.8\textwidth]{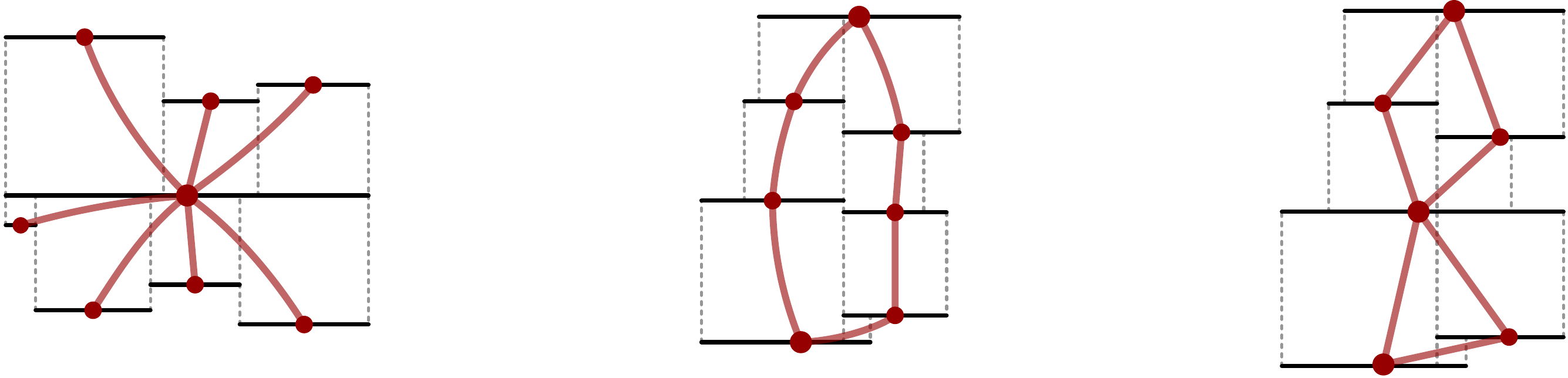}
	\caption{Local configurations in $\frak{m}_S$. Left: edges issuing from a vertex. Middle: edges around a face. Right: when a horizontal and a vertical segment in $S$ cross each other.}
	\label{fig_localderivation}
\end{figure}

As mentioned in the introduction, we can derive from each squared rectangle $S\in\mathcal{S}_n$ a rooted planar map $\frak{m}_S$ with $n+1$ edges. Precisely, $\frak{m}_S$ is constructed through the following steps:
\begin{enumerate}[label=\arabic*.]
	\item Assign to each maximal horizontal line segment $I$ contained in $S$ (including the top and bottom borders of the rectangle) a vertex $v_I$ of $\mathfrak{m}_S$. We draw $v_I$ as a dot placed at the midpoint of $I$.
	\item
	Assign to each square $s$ of $S$ an edge $e_s$ of $\frak{m}_S$, such that if $s$ joins the maximal horizontal segments $I_1$ and $I_2$ then $e_s$ joins the vertices $v_{I_1}$ and $v_{I_2}$.
	\item 
	Draw these edges within the rectangle in a non-intersecting way, such that for every maximal horizontal segment $I$, the cyclic order of the edges issuing from the vertex $v_I$ coincides with that of the squares issuing from $I$.
	This determines the planar structure of the graph.
	\item 
	Finally, draw an additional oriented edge outside of the rectangle, going from the bottom vertex to the top vertex, and take it as the root edge of the resulting planar map. This edge does not correspond to a square.
\end{enumerate}
See Figure \ref{fig_derivedmap} for examples and Figure \ref{fig_localderivation} for local pictures.
\begin{remark}
	Step 4 might seem artificial, as the additional edge encodes no more information than a choice of an outer face and two marked vertices incident to that face for the planar map given by steps 1-3 (cf.\ Remark \ref{rk_generalized}). However, it has the advantages of making many statements neater, for instance Proposition \ref{prop_simple} and Theorem \ref{thm_maptosquaring} \ref{item_thm_maptosquaring_3}: they do not hold without this additional edge. 
\end{remark}

 It is easy to see that the faces of $\frak{m}_S$ are in $1$-to-$1$ correspondence with those segments obtained from the maximal vertical line segments in $S$ by cutting along the horizontal segments (cf.\ Figure \ref{fig_localderivation}). In particular, if no vertical and horizontal line segments cross each other (i.e.\ if $S$ is \emph{non-crossing} as discussed below), then each face just corresponds to a maximal vertical segment. Note that:
 \begin{itemize}[leftmargin=1cm]
 \item  The faces on the right and the left of the root edge correspond to the left and right borders of the rectangle,
 respectively.
 \item A vertex $v$ and a face $f$ are incident if and only if the horizontal and vertical segments corresponding to $v$ and $f$ meet (i.e.\ if one segment has an endpoint lying on the other).
 \end{itemize}

\begin{figure}[ht]
	\centering
	\includegraphics[width=1\textwidth]{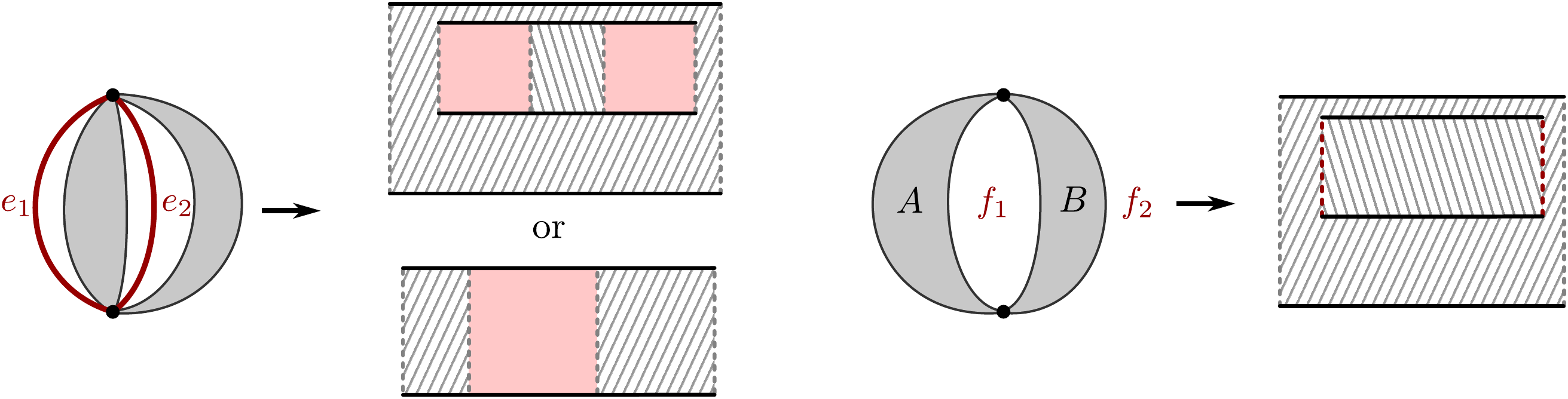}
	\caption{The squared rectangle $S$ when $\frak{m}_S$ is not $3$-connected. The hatched regions are tiled by squares.}
	\label{fig_nonthreeconnected}
\end{figure}

With the definition of $2$- and $3$-connectedness in \S \ref{sec_submapdensity}, we have:
\begin{proposition}\label{prop_simple}
For any squared rectangle $S\in\mathcal{S}$, the derived map $\frak{m}_S$ is $2$-connected. Moreover, if $S$ is simple and consists of  at least $3$ squares, then $\frak{m}_S$ is $3$-connected.
\end{proposition}
In other words, $\frak{m}_S$ belongs to the set of maps $\mathcal{B}$ defined in \S \ref{sec_submapdensity} in general, and belongs to the subset $\mathcal{C}$ if $S$ is simple and consists of at least $3$ squares (cf.\ Figure \ref{fig_derivedmap} for the two cases). More specifically, if $S\in\mathcal{S}_n$ then $\frak{m}_S\in\mathcal{B}_{n+1}$. 
\begin{proof}
An equivalent condition for a planar map $\frak{m}$ with a least two edges to be $2$-connected is that, as one walks around the boundary of any face of $\frak{m}$ once, no vertex is encountered multiple times (see Figure \ref{fig_multipletimes}).
By the last bullet point above, $\frak{m}_S$ satisfies this condition. 
\begin{figure}[ht]
	\centering
	\includegraphics[width=0.29\textwidth]{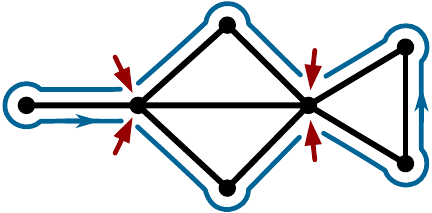}
	\caption{A non-$2$-connected planar map: when walking around a face (drawn as the outer face), one encounters some vertex multiple times.}
	\label{fig_multipletimes}
\end{figure}	
	
	Now assume that $S$ is simple and consists of at least $3$ squares. Suppose by contradiction that $\frak{m}_S$ is not $3$-connected, then either it has two edges $e_1$ and $e_2$ joining the same pair of vertices, or its $1$-skeleton is the union of two parts $A$ and $B$ such that $A\cap B$ consists of two vertices and each part has at least $3$ vertices. See Figure \ref{fig_nonthreeconnected}.
	
	In the former situation, if neither $e_1$ nor $e_2$ is the root edge, then $e_1$ and $e_2$ correspond to two squares in $S$ joining the same pair of horizontal line segments; if one of $e_1$ and $e_2$ is the root edge, then the other of them corresponds to a square joining the top and bottom border of $S$. Since $S$ consists of at least $3$ squares, it is not simple in both cases, a contradiction.
	
	In the latter situation, consider the faces $f_1$ and $f_2$ of $\frak{m}_S$ complement to $A$ and $B$, as shown in Figure \ref{fig_nonthreeconnected}. Since neither $A$ nor $B$ is a single edge, it cannot happen that $f_1,f_2$ are exactly the faces on the left and right of the root edge. Therefore, $f_1,f_2$ correspond to a pair of vertical line segments in $S$, different from the left and right borders, joining the same pair of horizontal line segments. Again, this implies that $S$ is not simple, a contradiction.
\end{proof}

Schramm \cite{Schramm1993} studied a different way of associating planar maps to squared rectangles, with vertices corresponding to squares. The significance of the way here lies in the fact that the heights of the horizontal segments form a function which is harmonic at all vertices apart from the top and bottom ones. Conversely, given a $2$-connected rooted planar map, such a function uniquely exists up to additive and multiplicative constants, and allows us to recover the squared rectangle. This gives a correspondence between $2$-connected rooted planar maps and squared rectangles, which is $1$-to-$1$ when restricted to \emph{non-crossing} squared rectangles. 
Theorem \ref{thm_maptosquaring} and Proposition \ref{prop_crossing} below provide a precise formulation of the converse construction and the last mentioned fact. We need the following notation and facts for planar maps $\frak{m}\in\mathcal{B}$:
\begin{itemize}[leftmargin=1cm]
	\item Recall from \S \ref{sec_submapdensity} that $\V{\frak{m}},\E{\frak{m}},\F{\frak{m}}$ are the sets of vertices, edges, and faces of $\frak{m}$, respectively.
We also let 
	\begin{itemize}	
    \item
    $\OE{\!\frak{m}}$ denote the set of \emph{oriented} edges, which are in $2$-to-$1$ correspondence with the edges; 
    \item $v_{\vec{e}}$ and $v'_{\vec{e}}$ denote the initial and terminal vertices of an oriented edge $\vec{e}\in\OE{\!\frak{m}}$, respectively;
	\item
     $\OE{\!\frak{m}}(v):=\{\vec{e}\in\OE{\!\frak{m}}\mid v_{\vec{e}}=v\}$ denote the set of oriented edges issuing from a given vertex $v$;   
      \item $f_{\vec{e}}$ and $f'_{\vec{e}}$ denote the faces on the left and on the right of $\vec{e}\in\OE{\!\frak{m}}$, respectively;
     \item $\vec{e}_\root \in\OE{\!\frak{m}}$ denote the root edge.
%     \item $f_\root$ and $f'_\root$ denote the faces on the right and on the left of $\vec{e}_\root$, respectively. 
	 \end{itemize}
	\item The \emph{gradient} and \emph{Laplacian} of a vertex function $h:\V{\frak{m}}\to\R$ are defined respectively by
\begin{equation}\label{eqn_gradient}
\begin{split}
	\nabla h:\OE{\!\frak{m}}\to\R,\quad &\nabla h(\vec{e}):=h(v'_{\vec{e}})-h(v_{\vec{e}}),\\
 	\Delta h:\V{\frak{m}}\to\R,\quad
 	&\Delta h(v):=\sum_{\vec{e}\in\OE{\!\frak{m}}(v)}\nabla h(\vec{e}).
 \end{split}
\end{equation}
The function $h$ is said to be \emph{harmonic} at $v\in\V{\frak{m}}$ if $\Delta h(v)=0$.
For a face function $h^*:\F{\frak{m}}\to \R$, we define $\nabla h^*$, $\Delta h^*$ and the notion of harmonicity in a dual way.
%based on viewing the faces on the left and on the right of any $\vec{e}\in\OE{\!\frak{m}}$ as the ``initial face'' and ``terminal face'' of $\vec{e}$, respectively.
	\item Let $h_\frak{m}:\V{\frak{m}}\to\R$ be the vertex function such that
	\begin{itemize}
	\item $h_\frak{m}(v_{\vec{e}_\root})=0$, $h_\frak{m}(v'_{\vec{e}_\root})=1$;
    \item $h_\frak{m}$ is harmonic on $\V{\frak{m}}\setminus\{v_{\vec{e}_\root}, v'_{\vec{e}_\root}\}$.
	\end{itemize}
	By the unique solvability of Dirichlet problem on graphs and the maximum principle (see e.g.\ \cite{PutmanHarmonicFunctionsFiniteGraphs}), such a function uniquely exists and has values in the interval $(0,1)$ except at $v_{\vec{e}_\root}$ and $v'_{\vec{e}_\root}$. Moreover, 
 it can be shown that 
 \begin{equation}\label{eqn_totalcurrent}
 \Delta h_\frak{m}(v_{\vec{e}_\root})=-\Delta h_\frak{m}(v'_{\vec{e}_\root}).
 \end{equation}
In the electrical network interpretation, this quantity represents the total electric current through the network, when the potential at $v_{\vec{e}_\root}$ and $v'_{\vec{e}_\root}$ are set to be $0$ and $1$, respectively.
	\item Let $h_\frak{m}^*:\F{\frak{m}}\to\R$ be the face function such that
	\begin{itemize}
		\item $h^*_{\frak{m}}(f'_{\vec{e}_\root})=0$;
		\item For any $\vec{e}\in\OE{\frak{m}}$ which is neither the root edge $\vec{e}_\root$ nor its reverse, we have 
		$\nabla h^*_{\frak{m}}(\vec{e})=\nabla h_{\frak{m}}(\vec{e})$,
		 i.e., the difference between the values of  $h^*_{\frak{m}}$ at the faces on the right and on the left of $\vec{e}$ coincides with the difference between the values of $h_\frak{m}$ at the terminal vertex and the initial vertex of $\vec{e}$ (this condition is preserved upon reversing $\vec{e}$.
	\end{itemize}
   More specifically, the second property allows us to extend the definition of $h_\frak{m}^*$ from $f'_{\vec{e}_\root}$ to the entire $\F{\frak{m}}$, face by face. 
   The harmonicity of $h_\frak{m}$ implies that this definition is unambiguous and 
  that $h_\frak{m}^*$ is harmonic on $\F{\frak{m}}\setminus\{f_{\vec{e}_\root},f'_{\vec{e}_\root}\}$.  
  Moreover, it is easy to see that $h^*_{\frak{m}}(f_{\vec{e}_\root})$ equals the quantity \eqref{eqn_totalcurrent}, hence we may write
  $$
  h_\frak{m}^*=\Delta h_\frak{m}(v_{\vec{e}_\root}) \big(1-h_{\frak{m}^*}\big),
  $$
 where $h_{\frak{m}^*}:\F{\frak{m}}\to\R$ is the face function which takes the values $0$ and $1$ at the faces $f_{\vec{e}}$ and $f'_{\vec{e}}$, respectively, and is harmonic at the other faces (equivalently, it is the above defined $h_\frak{m}$ with $\frak{m}$ replaced by the rooted planar map $\frak{m}^*$ dual to $\frak{m}$). 
\end{itemize}

The following property of the function $h_\frak{m}$ is the foundation of the construction:
\begin{lemma}\label{lemma_circleinterval}
Given $\frak{m}\in\mathcal{B}$, in the set $\OE{\!\frak{m}}(v)$ of oriented edges issuing from a vertex $v\in\V{\frak{m}}\setminus\{v_{\vec{e}_\root}, v'_{\vec{e}_\root}\}$, the subsets where the above function $h_\frak{m}$ has positive and negative gradient, respectively, namely
	$$
	\OE{\!\frak{m}}^+(v):=\big\{\vec{e}\in\OE{\!\frak{m}}(v)\,\big|\,\nabla h_\frak{m}(\vec{e})>0\big\},\quad 	\OE{\!\frak{m}}^-(v):=\big\{\vec{e}\in\OE{\!\frak{m}}(v)\,\big|\,\nabla h_\frak{m}(\vec{e})<0\big\},
	$$
	are both continuous intervals in $\OE{\!\frak{m}}(v)$ with respect to the cyclic order given by the planar structure.
\end{lemma}
Here, in a set $E$ equipped with cyclic order, a \emph{continuous interval} refers to a subset $I\subset E$ such that there does not exist any quadruple of distinct elements $a,a',b,b'\in E$ following the order, with $a,b\in I$ and $a',b'\in E\setminus I$. When $\frak{m}$ does not have multiple edges, $\OE{\!\frak{m}}(v)$ can be identified with the neighboring vertices of $v$, while $\OE{\!\frak{m}}^+(v)$ (resp.\ $\OE{\!\frak{m}}^-(v)$) corresponds to the neighboring vertices where $h_\frak{m}$ has higher (resp.\ lower) values than $h_\frak{m}(v)$.
\begin{proof}
The definition of harmonicity implies that any oriented edge $\vec{e}\in\OE{\!\frak{m}}$ where $\nabla h_\frak{m}$ is positive can be extended to an oriented path $\ell_{\vec{e}}$ formed by consecutive oriented edges, going from the initial vertex of the root edge to the terminal vertex, such that $\nabla h_\frak{m}$ is positive at every edge. If $\OE{\!\frak{m}}^+(v)$ is not a continuous interval in $\OE{\!\frak{m}}(v)$, then there exist $\vec{e}_1,\vec{e}_2\in\OE{\!\frak{m}}^+(v)$ separated by elements of $\OE{\!\frak{m}}(v)\setminus\OE{\!\frak{m}}^+(v)$. The parts of the paths $\ell_{\vec{e}_1}$ and $\ell_{\vec{e}_2}$ between $v$ and their next intersection point form a simple cycle $c$, which cuts $\frak{m}$ into two disk maps $\frak{p}$ and $\frak{p}'$, glued together along $c=\pa\frak{p}=\pa\frak{p}'$. Since the only vertices at which $h_\frak{m}$ is not harmonic, namely $v_{\vec{e}_\root}$ and $v'_{\vec{e}_\root}$, are connected by an edge, it cannot happen that the interiors of $\frak{p}$ and $\frak{p}'$ each contain such a vertex. Therefore, $h_\frak{m}$ is harmonic in the interior of at least one of the disk maps, say $\frak{p}$. However, by construction, the values of $h_\frak{m}$ on all vertices of the boundary cycle $\pa \frak{p}=c$ other than $v$ is larger than $h_\frak{m}(v)$, while the value on some interior vertex of $\frak{p}$ is at most $h_\frak{m}(v)$. This contradicts the maximum principle.
\end{proof}

\begin{figure}[ht]
	\centering
	\includegraphics[width=1\textwidth]{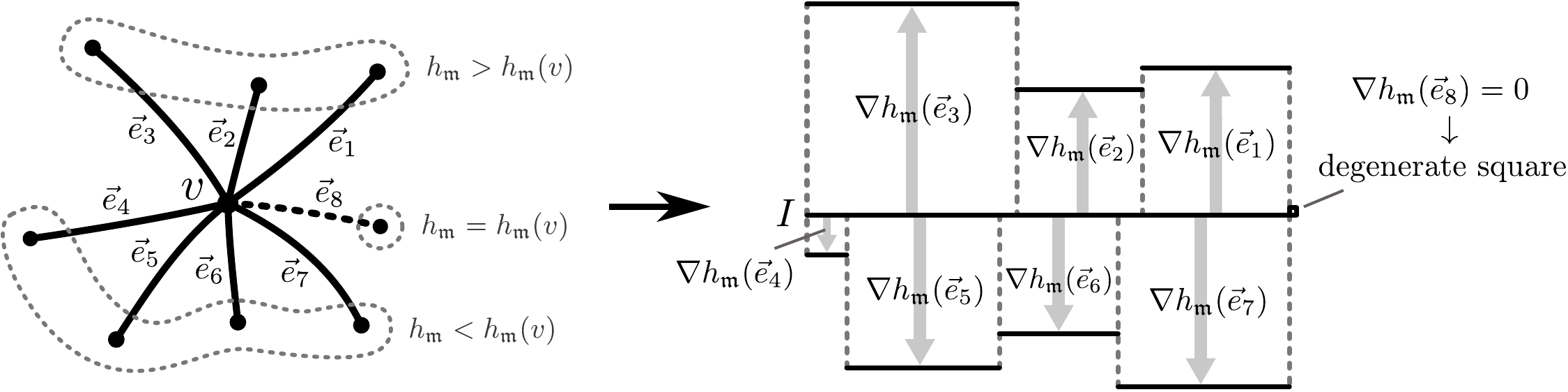}
	\caption{Local assignment rule to construct a squared rectangle from a planar map $\frak{m}\in\mathcal{B}$: The oriented edges $\vec{e}\in\OE{\!\frak{m}}(v)$ issuing from a vertex $v\in\V{\frak{m}}\setminus\{v_{\vec{e}_\root}, v'_{\vec{e}_\root}\}$ correspond, in a manner preserving the cyclic order, to the squares aligned along some horizontal line segment $I$. The signed distance from $I$ to the other horizontal side of the square is $\nabla h_\frak{m}(\vec{e})$ (if $\nabla h_\frak{m}(\vec{e})=0$, the square degenerates to a point and must be at the left or right end of $I$; by harmonicity, the squares lying above and below $I$ have the same total width).		 
    The same rule applies to the initial vertex $v_{\vec{e}_\root}$ (resp.\  terminal vertex $v'_{\vec{e}_\root}$) of the root edge, except that all the squared are nondegenerate and placed above (resp.\ below) $I$.}
	\label{fig_localassignment}
\end{figure}
Given a planar map $\frak{m}\in\mathcal{B}$, this lemma allows us to recover the first configuration of squares in Figure \ref{fig_localderivation} from the values of $\nabla h_\frak{m}$ on $\OE{\!\frak{m}}(v)$, in the way indicated by Figure \ref{fig_localassignment}, and assemble such configurations to build a squared rectangle. We formulate the construction as the following theorem and omit the proof.
\begin{theorem}\label{thm_maptosquaring}
Given $\frak{m}\in\mathcal{B}$, the local assignment rule described in Figure \ref{fig_localassignment} uniquely defines a squared rectangle. Assigning to every $\frak{m}$ the squared rectangle thus defined gives a mapping
$$
\Phi:\mathcal{B}\to \mathcal{S}
$$
with the following properties:
\begin{enumerate}[label=(\arabic*)]
	\item\label{item_thmmaptosquaring1} Each vertex $v\in\V{\frak{m}}$, face $f\in\F{\frak{m}}$, and non-root edge $e\in\E{\frak{m}}$ correspond to the following parts, respectively, in the squared rectangle $\Phi(\frak{m})$ (each part is allowed to degenerate to a point): 
	\begin{itemize}
		\item a horizontal line segment of height (i.e.\ $y$-coordinate) $h_\frak{m}(v)$;
		\item a vertical line segment with $x$-coordinate $h^*_\frak{m}(f)$;
		\item a square of side length $|\nabla h_\frak{m}(\vec{e})|$, where $\vec{e}\in\OE{\!\frak{m}}$ is given by endowing $e$ with an orientation.
	\end{itemize}
	\item $\Phi$ is left-inverse to the mapping $\mathcal{S}\to\mathcal{B}$ assigning to every squared rectangle $S\in\mathcal{S}$ its derived map $\frak{m}_S$ (i.e., $\Phi(\frak{m}_S)=S$ for any $S\in\mathcal{S}$). As a consequence, $\Phi$ is surjective.
	\item\label{item_thm_maptosquaring_3}
   Suppose $\frak{m}_1\in\mathcal{B}$ is obtained from $\frak{m}$ by reversing the root edge, $\frak{m}_2\in\mathcal{B}$ is the mirror image of $\frak{m}$, and $\frak{m}^*\in\mathcal{B}$ is the planar map dual to $\frak{m}$ (rooted in the edge dual to $\vec{e}_\root$, oriented from $f_{\vec{e}_\root}$ to $f'_{\vec{e}_\root}$). Then the squared rectangles $\Phi(\frak{m}_1)$, $\Phi(\frak{m}_2)$ and $\Phi(\frak{m}^*)$ are obtained from $\Phi(\frak{m})$ by $180^\circ$-rotation, reflection about the vertical axis, and clockwise $90^\circ$-rotation, respectively.
\end{enumerate}
\end{theorem}

\begin{figure}[ht]
	\centering
	\includegraphics[width=1\textwidth]{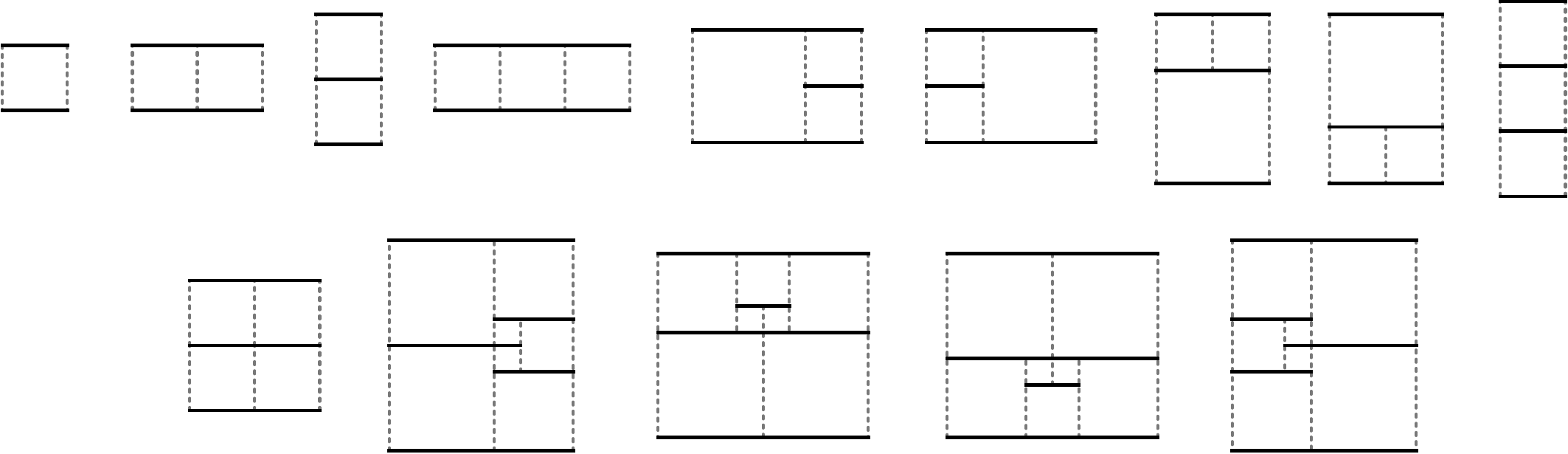}
	\caption{The squared rectangle $\Phi(\frak{m})$ for all the maps $\frak{m}$ from Figure \ref{fig_smallmaps}.}
	\label{fig_smallsquaredrectangles}
\end{figure}
The mapping $\Phi$ is not surjective, and can send a $3$-connected map to a non-simple squared rectangle, as the examples in Figure \ref{fig_smallsquaredrectangles} already show. These pathologies, along with the degeneration of squares, all arise from the same source and disappear once we restrict ourselves to non-crossing squared rectangles, as explained next.
This will not be used in the proof of Theorem \ref{thm_intro} but is needed in the discussion of open question in \S \ref{sec_open}.

A squared rectangle is said to be \emph{crossing} if it contains $4$ squares sharing a vertex. 
While it is easy to construct crossing squared rectangles that are not simple,
the second example in Figure \ref{fig_derivedmap} is one of the smallest (order $17$) simple perfect crossing squared rectangles, as found by Gambini \cite[\S 2.6.1]{Gambini1999Carres}.
Letting $\mathcal{S}^\nc\subset\mathcal{S}$ denote the set of all non-crossing squared rectangles, we have:  
\begin{proposition}\label{prop_crossing}
Given $\frak{m}\in\mathcal{B}$, the squared rectangle $\Phi(\frak{m})$ is crossing if and only if $\frak{m}$ satisfies either of the conditions
\begin{enumerate}[label=(\alph*)]
	\item\label{item_crossingA} The function $h_\frak{m}$ has the same value at two vertices incident to the same face.
	\item\label{item_crossingB} The function $h^*_\frak{m}$ has the same value at two faces incident to the same vertex.
\end{enumerate}
Moreover, the map $\Phi$ is injective on
$\Phi^{-1}(\mathcal{S}^\nc)=\big\{\frak{m}\in\mathcal{B}\,\big|\,\text{$\frak{m}$ satisfies neither \ref{item_crossingA} nor \ref{item_crossingB}}\,\big\}$.
\end{proposition}

\begin{figure}[ht]
	\centering
	\includegraphics[width=1\textwidth]{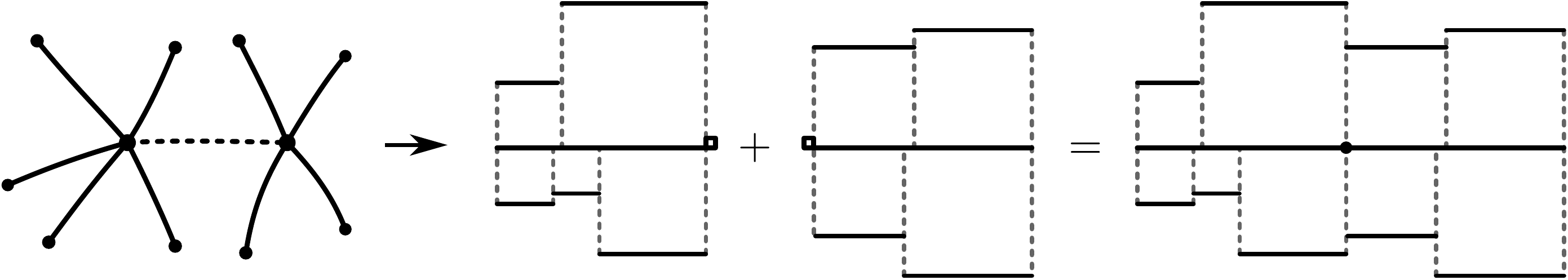}
	\caption{Proof of Lemma \ref{lemma_crossing} when both ends of the edge $\vec{e}$ (dashed) are non-redundant.}
	\label{fig_circleintervallemma}
\end{figure}

Note that if $\nabla h_\frak{m}$ vanishes at an edge, then conditions \ref{item_crossingA} and \ref{item_crossingB} are both satisfied, as $h_\frak{m}$ (resp.\ $h^*_\frak{m}$) has the same value at both endpoints (resp.\ faces on both sides) of that edge. This is the case where a square in $\Phi(\frak{m})$ degenerates to a point.
To prove the proposition, we first note that $\Phi(\frak{m})$ is crossing in this case:
\begin{lemma}\label{lemma_crossing}
If $\nabla h_\frak{m}(\vec{e})=0$ for some $\vec{e}\in\OE{\!\frak{m}}$, then $\Phi(\frak{m})$ is crossing.
\end{lemma}
\begin{proof}
It can happen that $\nabla h_\frak{m}$ vanishes at all the edges issuing from some vertex. Let us call such a vertex \emph{redundant}. We claim that any \emph{connected component} of redundant vertices (i.e., maximal subset of such vertices with the property that any two elements are connected by a path formed by vertices belonging to the subset and edges where $\nabla h_\frak{m}$ vanish) is attached to the rest of $\frak{m}$ at exactly two vertices, as Figure \ref{fig_redundant} shows. To prove this, we observe that: 
\begin{itemize}
	\item Deleting a connected component of redundant vertices, along with the edges issuing from them, yields a planar map $\frak{m}'$ on which $h_\frak{m}$ is still harmonic (away from $v_{\vec{e}_\root}$ and $v'_{\vec{e}_\root}$).
	\item In a way dual to Lemma \ref{lemma_circleinterval}, for any face $f$ of $\frak{m}$ not adjacent to the root edge, the boundary edges of $f$ where $\nabla h_\frak{m}$ takes positive and negative values, respectively, form two continuous intervals.
\end{itemize}
\begin{figure}[ht]
	\centering
	\includegraphics[width=0.62\textwidth]{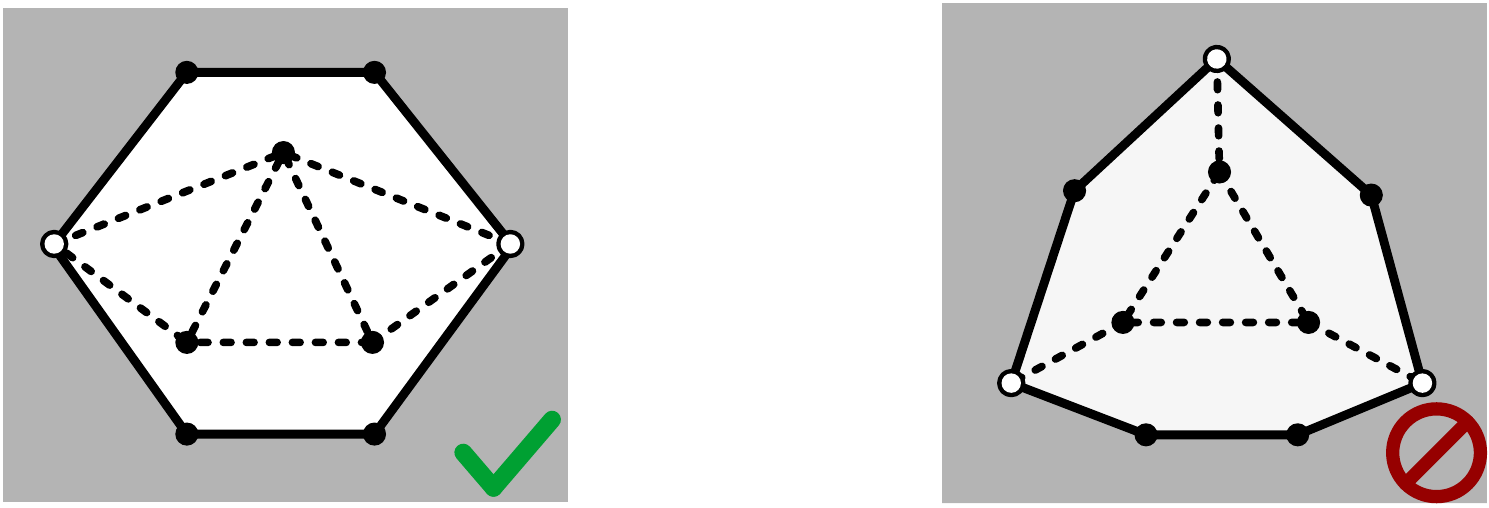}
	\caption{A connected component of redundant vertices is attached to the rest of $\frak{m}$ at two vertices (the hollow dots), not three or more. $\nabla h_\frak{m}$ vanishes at the dashed edges.	}
	\label{fig_redundant}
\end{figure}
If a connected component $C$ is attached to the rest of $\frak{m}$ at the vertices $v_1,\cdots,v_k$, $k\geq3$, then in the map $\frak{m}'$ given by deleting $C$, the boundary circle of the face where $C$ was placed is separated by $v_1,\cdots,v_k$ into $k$ intervals. Since $h_\frak{m}(v_1)=\cdots=h_\frak{m}(v_k)$, each interval consists of at least one edge where $\nabla h_\frak{m}$ is positive and one edge where $\nabla h_\frak{m}$ is negative. This yields a contradiction with the second bullet point above and proves the claim.

By the claim, we may modify the map $\frak{m}$ by replacing each connected component of redundant vertices with an edge. The function $h_\frak{m}$ of the modified map is given by restricting the original one. It no longer has redundant vertices and yields the same squared rectangle as the original $\frak{m}$. This reduces the required statement to the case where there is no redundant vertex, but as shown by Figure \ref{fig_circleintervallemma}, this case follows immediately from the local assignment rule (Figure \ref{fig_localassignment}).
\end{proof}

\begin{proof}[Proof of Proposition \ref{prop_crossing}]
To prove the ``if and only if'' statement, by Lemma \ref{lemma_crossing}, we may assume that $\nabla h_\frak{m}$ does not vanish. 
%If condition \ref{item_crossingB} holds, so that 
%\begin{equation}\label{eqn_crossingproof1}
%\nabla h^*_\frak{m}(f_1)=\nabla h^*_\frak{m}(f_2)
%\end{equation}
%for faces $f_1,f_2$ incident to the same vertex $v$, then $f_1$ and $f_2$ separate $\OE{\!\frak{m}}(v)$ into two parts $E_1$ and $E_2$, while the definition of $h^*_{\frak{m}}$ implies that \eqref{eqn_crossingproof1} is equivalent to either of the equations
%$$
%\sum_{\vec{e}\in E_1\cap \OE{\!\frak{m}}^+(v)}\nabla h_\frak{m}(\vec{e})=-\sum_{\vec{e}\in E_1\cap \OE{\!\frak{m}}^-(v)}\nabla h_\frak{m}(\vec{e}),\quad \sum_{\vec{e}\in E_2\cap \OE{\!\frak{m}}^+(v)}\nabla h_\frak{m}(\vec{e})=-\sum_{\vec{e}\in E_2\cap \OE{\!\frak{m}}^-(v)}\nabla h_\frak{m}(\vec{e}).
%$$
%Let $\ell_1,\ell_2$ denote the values of the two equations, respectively, which are nonzero by assumption. It follows that in the local assignment rule (Figure \ref{fig_localassignment}), the point on the horizontal segment $I$ in distance $\ell_1$ from the left end and distance $\ell_2$ from the right end is a crossing point
%(see Figure \ref{fig_crossingproof}). 
In this case, if condition \ref{item_crossingA} or \ref{item_crossingB} holds, then as Figure \ref{fig_crossingproof} shows, Theorem \ref{thm_maptosquaring} \ref{item_thmmaptosquaring1} implies that $\Phi(\frak{m})$ is crossing.
\begin{figure}[ht]
	\centering
	\includegraphics[width=0.95\textwidth]{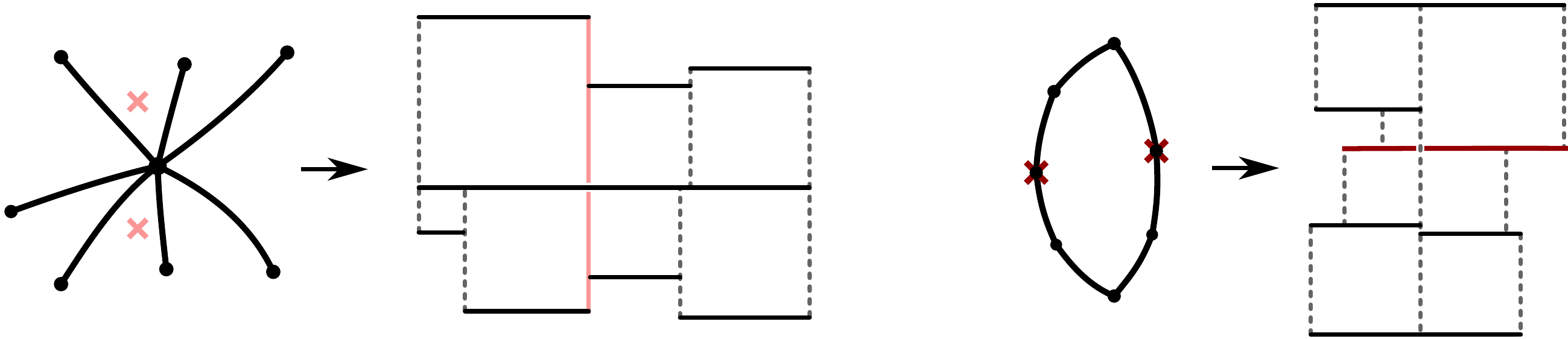}
	\caption{The situations where condition \ref{item_crossingB} holds for two non-adjacent faces (left), and condition \ref{item_crossingA} holds for two non-adjacent vertices (right).}
	\label{fig_crossingproof}
\end{figure}
Conversely, if the squared rectangle $\Phi(\frak{m})$ is crossing, namely a horizontal and a vertical segment in it cross each other, then, depending on whether the horizontal segment is given by a single vertex of $\frak{m}$ via the local assignment rule (Figure \ref{fig_localassignment}) or split into two parts by the crossing point and given by two vertices, we are in the two situations of Figure \ref{fig_crossingproof}, respectively, so \ref{item_crossingA} or \ref{item_crossingB} holds accordingly.

Finally, for the ``moreover'' statement, assume that the squared rectangle $S=\Phi(\frak{m})$ is non-crossing. By Lemma \ref{lemma_crossing}, the squares in $S$ are in $1$-to-$1$ correspondence with the non-root edges of $\frak{m}$. In view of the local assignment rule, we infer that the maximal horizontal segments in $S$ are also in $1$-to-$1$ correspondence with the vertices of $\frak{m}$, and hence $\frak{m}$ is exactly the map $\frak{m}_S$ derived from $S$. This implies the required injectivity and completes the proof.
\end{proof}

\begin{figure}[ht]
	\centering
	\includegraphics[width=0.72\textwidth]{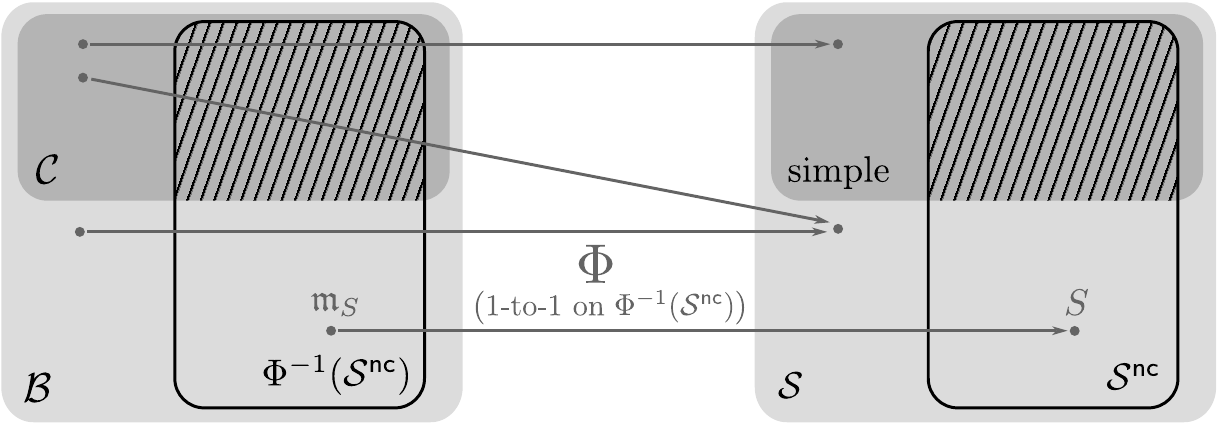}
	\caption{The mapping $\Phi$ in Theorem \ref{thm_maptosquaring}.}
	\label{fig_schematic}
\end{figure}

In summary, we have the schematic picture in Figure \ref{fig_schematic} for the ``planar map to squared rectangle'' mapping $\Phi$, where the most interesting and well-behaved part is the $1$-to-$1$ correspondence between the hatched regions, namely, the set $\mathcal{C}\cap \Phi^{-1}(\mathcal{S}^\nc)$ of rooted $3$-connected maps $\frak{m}$ with $\Phi(\frak{m})$ non-crossing, on the one hand, and the set of non-crossing simple squared rectangles, on the other hand.

\begin{remark}\label{rk_generalized}
The construction can be generalized in several ways: by letting two vertices not incident to the same face play the role of $v_{\vec{e}_\root}$ and $v'_{\vec{e}_\root}$, one gets squared cylinders (see \cite{BenjaminiSchramm1996}); by putting weights (resistors) on the edges, one gets tilings of rectangles by rectangles; one may also consider planar Markov chains more general than those given by edges weights to obtain trapezoid tilings \cite{Kenyon1998}. The original construction and these generalized ones can be adapted to infinite planar maps (see \cite{AddarioBerryLeavitt2016, BenjaminiSchramm1996, Georgakopoulos2016BoundarySquareTiling}).
\end{remark}

\section{Imperfect patches and proof of Theorem \ref{thm_intro}}\label{sec_proof}

Given a disk map $\frak{p}$, namely a finite cellular decomposition of a closed disk, we let $\pa\V{\frak{p}}\subset\V{\frak{p}}$ denote the set of boundary vertices.
In order to prove Theorem \ref{thm_intro}, we introduce: 
\begin{definition}
A disk map $\frak{p}$ is called an \emph{imperfect patch} if it has two oriented edges $\vec{e}_1,\vec{e}_2\in\OE{\!\frak{p}}$ such that for any vertex function $h:\V{\frak{p}}\to\R$ which is harmonic on $\V{\frak{p}}\setminus\pa\V{\frak{p}}$, we have $\nabla h(\vec{e}_1)=\nabla h(\vec{e}_2)$.
\end{definition}
See \eqref{eqn_gradient} for the definition of harmonicity and the gradient $\nabla h$.
By the unique solvability of Dirichlet problem on graphs (see e.g.\ \cite{PutmanHarmonicFunctionsFiniteGraphs}), any boundary function $h:\pa\V{\frak{p}}\to\R$ can be uniquely extended to the entire $\V{\frak{p}}$ such that the extension is harmonic on $\V{\frak{p}}\setminus\pa\V{\frak{p}}$. Generalizing Theorem \ref{thm_maptosquaring}, it can be shown that the extension roughly determines a \emph{squared polygon} $P$, namely a polygon endowed with a tiling by finitely many squares (see Figure \ref{fig_configurationAintro} for examples), such that
\begin{itemize}[leftmargin=1cm]
	\item 
    the polygon has $2|\pa\V{\frak{p}}|$ sides, half of which are horizontal and the other half vertical.
%	\item 
%	the horizontal sides are in $1$-to-$1$ correspondence with the boundary vertices of $\frak{p}$, with heights given by $h|_{\pa\V{\frak{p}}}$;
	\item 
    the interior edges of $\frak{p}$ correspond to the squares in $P$;
	\item 
    each vertex $v\in\V{\frak{p}}$ corresponds to a maximal horizontal line segment $I_v$  in the tile boundaries; 
    in particular, $v\in\pa\V{\frak{p}}$ if and only if a part of $I_v$ is a horizontal side of the polygon.
    \item  
	the horizontal segment $I_v$ has height $h(v)$; in particular, $h|_{\pa\V{\frak{p}}}$ gives the heights of the horizontal sides and determines the entire squared polygon. 
\end{itemize}
As $h|_{\pa\V{\frak{p}}}$ varies, the shape of the polygon and the tiling vary accordingly, while the ``underlying diagram'' $\frak{p}$ remains fixed. Thus, $\frak{p}$ being an imperfect patch signifies that two of the squares have the same size no matter how $h|_{\pa\V{\frak{p}}}$ varies. 
Note, however, that this is only a rough  description, where we ignore pathological behaviors 
similar to the one caused by crossing squared rectangles in the last section, namely degeneration of a side of $P$ or a square to a point and coalescence of the diagram.

\begin{figure}[ht]
	\centering
	\includegraphics[width=0.85\textwidth]{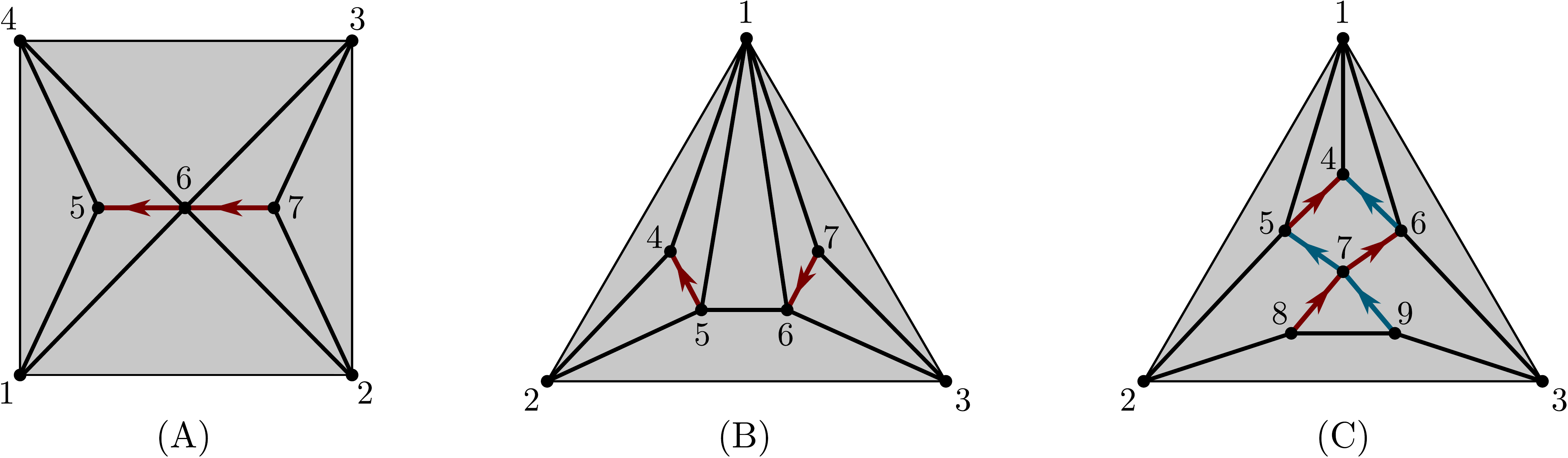}
	\caption{Examples of imperfect patches. The oriented edges at which $\nabla h$ takes the same value are marked.
	(A) and (B) are the only smallest and second smallest examples, respectively, in terms of the number of interior edges. They are obtained from the same planar map by deleting different outer faces. (C) is the smallest example with the property that $\nabla h$ takes the same value at three different oriented edges. It actually has two triples of oriented edges, marked by different colors, where $\nabla h$ has the same values respectively.}
	\label{fig_imperfectpatches}
\end{figure}

\begin{figure}[ht]
	\centering
	\includegraphics[width=0.99\textwidth]{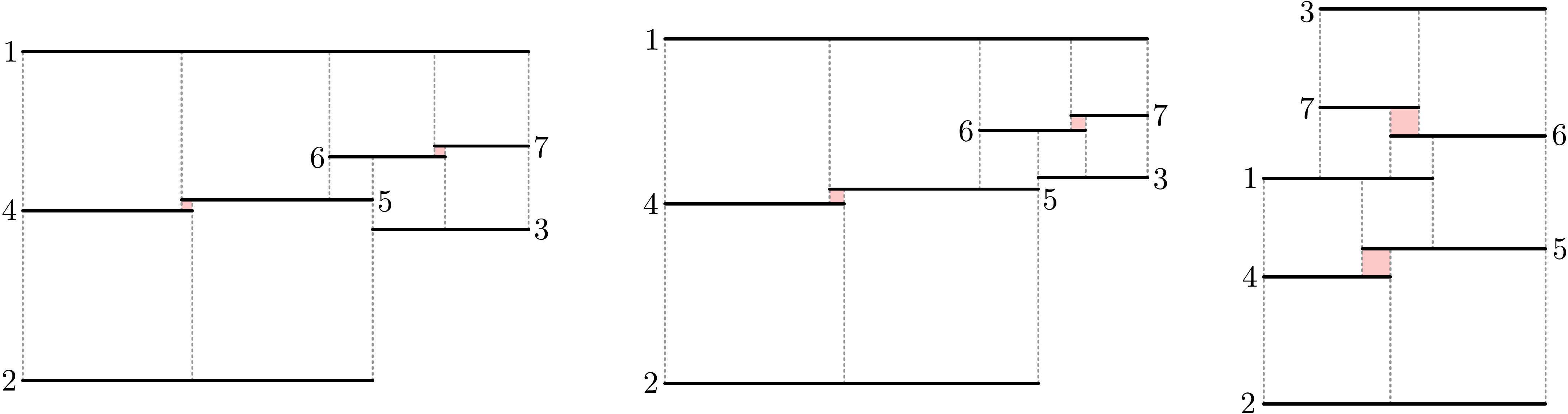}
	\caption{Some squared polygons associated to the imperfect patch (B).}
	\label{fig_configurationB}
\end{figure}

\begin{figure}[ht]
	\centering
	\includegraphics[width=0.97\textwidth]{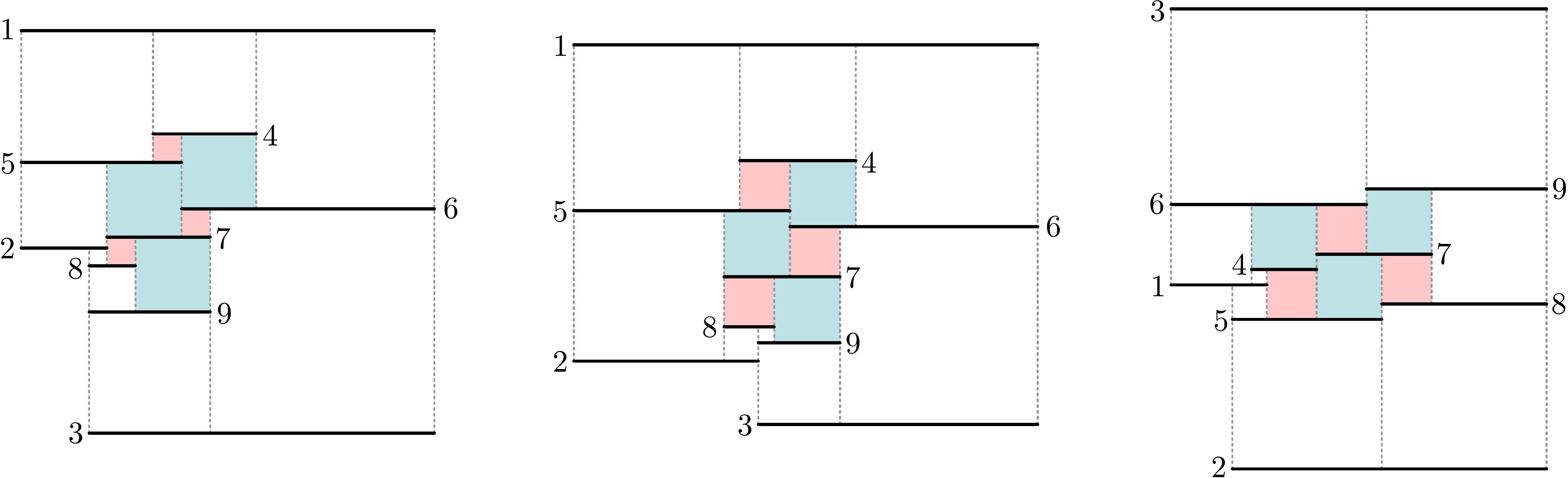}
	\caption{Some squared polygons associated to the imperfect patch (C). Each contains two equal-sized triples of squares, marked by different colors.}
	\label{fig_configurationC}
\end{figure}

Key to the proof of Theorem \ref{thm_intro} is the fact that there do exist $3$-connected imperfect patches. Figure \ref{fig_imperfectpatches} shows three examples that we find by computer search, the first already exhibited in Figure \ref{fig_configurationAintro}. To check that they are indeed imperfect patches, we consider a vertex function $h$ which is harmonic at every interior vertex and has value $h_i$ at the vertex with label $i$. By solving linear systems, we obtain the following expressions for the interior values in terms of boundary values, which imply the required property:
%$$
%\text{(A)}
%\begin{cases}
%	h_5=\dfrac{1}{12}(5h_1+h_2+h_3+5h_4)\\[8pt]
%	h_6=\dfrac{1}{4}(h_1+h_2+h_3+h_4)\\[8pt]
%	h_7=\dfrac{1}{12}(h_1+5h_2+5h_3+h_4)
%\end{cases}
%\qquad
%\begin{array}{l}
%h_5-h_6=h_6-h_7\\[4pt]
%\ \ =\dfrac{1}{6}(h_1-h_2-h_3+h_4)
%\end{array}
%$$
%$$
%\text{(B)}
%\begin{cases}
%	h_4=\dfrac{1}{28}(14h_1+13h_2+h_3)\\[8pt]
%    h_5=\dfrac{1}{28}(14h_1+11h_2+3h_3)\\[8pt]    
%    h_6=\dfrac{1}{28}(14h_1+3h_2+11h_3)\\[8pt]
%	h_7=\dfrac{1}{28}(14h_1+h_2+13h_3)
%\end{cases}
%\qquad\quad
%\begin{array}{l}
%	h_4-h_5=h_7-h_6\\[4pt]
%	\ \ =\dfrac{1}{14}(h_2-h_3)
%\end{array}
%\hspace{0.9cm}
%$$
%$$
%\text{(C)}
%\begin{cases}
%	h_4=\dfrac{1}{6}(4h_1+h_2+h_3)\\[8pt]
%	h_5=\dfrac{1}{8}(4h_1+3h_2+h_3)\\[8pt]
%	h_6=\dfrac{1}{8}(4h_1+h_2+3h_3)\\[8pt]
%	h_7=\dfrac{1}{3}(h_1+h_2+h_3)\\[8pt]
%	h_8=\dfrac{1}{24}(4h_1+13h_2+7h_3)\\[8pt]
%	h_9=\dfrac{1}{24}(4h_1+7h_2+13h_3)
%\end{cases}
%\qquad
%\begin{array}{l}
%	h_5-h_6=h_6-h_7\\[4pt]
%	\ \ =\dfrac{1}{6}(h_1-h_2-h_3+h_4)
%\end{array}
%$$
\begin{equation}\label{eqn_patch1}\tag{A}
	\matrix{h_5\\h_6\\h_7}=\frac{1}{12}
	\matrix{
		5&1&1&5\\
		3&3&3&3\\
		1&5&5&1\\
	}
	\matrix{h_1\\h_2\\h_3\\h_4}
	\ \Rightarrow \
	h_5-h_6=h_6-h_7=\dfrac{1}{6}(h_1-h_2-h_3+h_4);
\end{equation}
\begin{equation}\label{eqn_patch2}\tag{B}
	\matrix{h_4\\h_5\\h_6\\h_7}=\frac{1}{28}
	\matrix{
	14&13&1\\
	14&11&3\\
	14&3&11\\
	14&1&13\\
    }
   \matrix{h_1\\h_2\\h_3}
	\ \Rightarrow \
 h_4-h_5=h_6-h_7=\dfrac{1}{14}(h_2-h_3);\hspace{1.4cm}
\end{equation}
\begin{equation}\label{eqn_patch3}\tag{C}
	\hspace{0.9cm}
	\matrix{h_4\\h_5\\h_6\\h_7\\h_8\\h_9}=
	\frac{1}{24}
	\matrix{
		16&4&4\\
		12&9&3\\
		12&3&9\\
		8&8&8\\
		4&13&7\\
		4&7&13
	}
	\matrix{h_1\\h_2\\h_3}
	\ \Rightarrow \
\begin{cases}
		h_4-h_5=h_6-h_7=h_7-h_8=\dfrac{4h_1-5h_2+h_3}{24},\\[9pt]
		h_4-h_6=h_5-h_7=h_7-h_9=\dfrac{4h_1+h_2-5h_3}{24}.
\end{cases}
\end{equation}
Figures \ref{fig_configurationAintro}, \ref{fig_configurationB} and \ref{fig_configurationC} illustrate the squared polygons determined by some choices of $h$ on each of the imperfect patches (A), (B) and (C), respectively, with squares of equal size marked by colors.

%\begin{figure}[ht]
%	\centering
%	\includegraphics[width=1.03\textwidth]{configurationA.pdf}
%	\caption{Some squared polygons associated to the imperfect patch (A). Each horizontal line segment corresponds to the vertex of the disk map with the same label. The heights of the boundary segments $1$, $2$, $3$ and $4$ determine the configuration. The two colored squares are equal in size regardless of the choice of heights. Figures \ref{fig_configurationB} and \ref{fig_configurationC} below are similar.}
%	\label{fig_configurationA}
%\end{figure}

\begin{figure}[ht]
	\centering
	\includegraphics[width=1\textwidth]{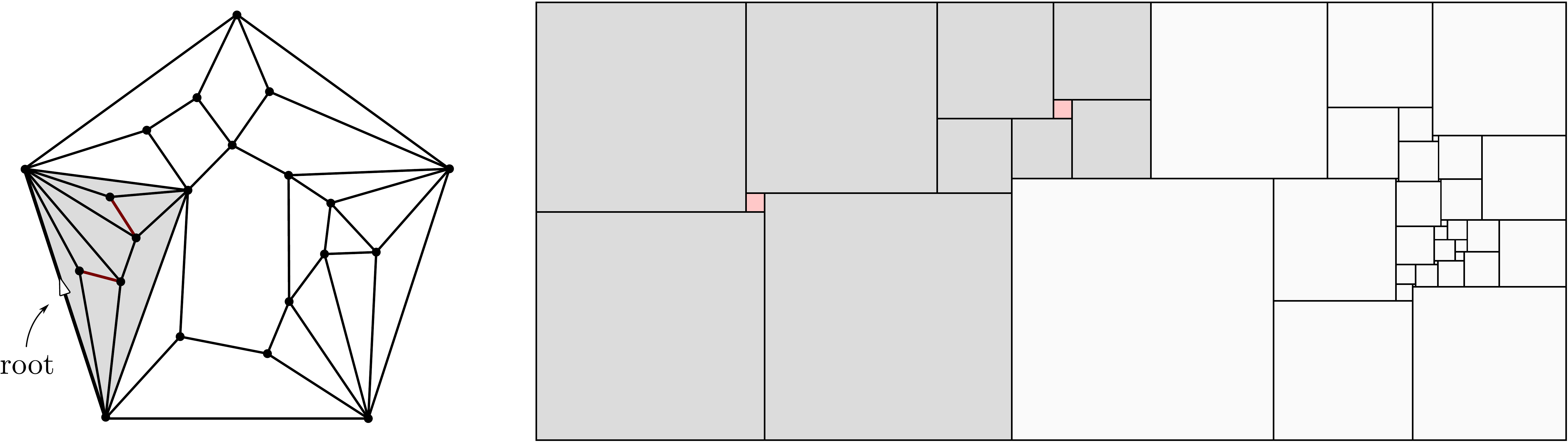}
	\caption{A rooted planar map $\frak{m}\in\mathcal{C}_{45}$ containing the imperfect patch (B) of Figure \ref{fig_imperfectpatches} and the corresponding squared rectangle $\Phi(\frak{m})\in\mathcal{S}_{44}$. The root edge of $\frak{m}$ is on the boundary of the patch. The patch corresponds to the shaded part of $\Phi(\frak{m})$, which is exactly the second configuration in Figure \ref{fig_configurationB}.}
	\label{fig_containingimperfect}
\end{figure}

\begin{proof}[Proof of Theorem \ref{thm_intro}]
Let $\mathcal{S}_n$ be the set of all squared rectangles with $n$ squares as defined in \S \ref{sec_relation}. In view of \eqref{eqn_ps}, we only need to show that
\begin{equation}\label{eqn_proofmain1}
	\big|\big\{S\in\mathcal{S}_n\,\big|\,\text{$S$ is simple and perfect}\,\big\}\big|=O(\rho^n) \ \text{ as } n\to \infty
\end{equation}
for some $0<\rho<4$.

Consider the ``planar map to squared rectangle'' mapping $\Phi:\mathcal{B}\to \mathcal{S}$ from Theorem \ref{thm_maptosquaring} and fix a rooted $3$-connected planar map with $n+1$ edges $\frak{m}\in\mathcal{C}_{n+1}\subset\mathcal{B}_{n+1}$. The squared rectangle $\Phi(\frak{m})$ has at most $n$ squares. We claim that if $\Phi(\frak{m})$ has exactly $n$ squares (i.e.\ no square degenerates to a point) and is perfect, then $\frak{m}$ cannot contain any $3$-connected imperfect patch $\frak{p}$ as a submap in such a way that the root edge of $\frak{m}$ lies outside or on the boundary of that submap. To show this, note that each non-root edge $e$ of $\frak{m}$ corresponds to a square in $\Phi(\frak{m})$, whose side length equals the difference of the function $h_\frak{m}$ at the two ends of $e$ (see \S \ref{sec_relation}). If $\frak{m}$ contains $\frak{p}$ in the mentioned way, then $h_\frak{m}$ is harmonic in the interior of $\frak{p}$. By the definition of imperfect patches, it follows that $\frak{p}$ has two edges corresponding to squares in $\Phi(\frak{m})$ with the same side length (see Figure \ref{fig_containingimperfect} for a concrete example), a contradiction.

The claim implies that if $\Phi(\frak{m})$ has $n$ squares and is perfect, then $\frak{m}$ does not contain two or more disjoint copies of $\frak{p}$, because if it does, then the root edge of $\frak{m}$ lies outside or on the boundary of at least one copy.
Thus, we have established the following inclusion for any $3$-connected imperfect patch $\frak{p}$:
\begin{equation}\label{eqn_proofmain2}
	\begin{split}
&\big\{\frak{m}\in\mathcal{C}_{n+1}\,\big|\,\text{$\Phi(\frak{m})$ has $n$ squares and is perfect}\,\big\}\\
&\subset \big\{\frak{m}\in\mathcal{C}_{n+1}\,\big|\,\text{$\frak{m}$ contains no more than $1$ disjoint copy of $\frak{p}$}\,\big\}.
\end{split}
\end{equation}
By Theorem \ref{thm_maptosquaring} and Proposition \ref{prop_simple}, $S\mapsto\frak{m}_S$ is an injection from $\big\{S\in\mathcal{S}_n\,\big|\,\text{$S$ is simple and perfect}\,\big\}$ to the first set in \eqref{eqn_proofmain2}, whereas Theorem \ref{thm_BGR} implies that the cardinal of the second set in \eqref{eqn_proofmain2} is $O(\rho^n)$ with $0<\rho<4$. The required estimate \eqref{eqn_proofmain1} follows.
\end{proof}

%\begin{remark}\label{rk_simplerresult}
%Without using the submap density theorem, we may still show the weaker result that
%$$
%\limsup_{n\to\infty}\frac{p_n}{c_{n+1}/2^3}<1,
%$$
%which disproves Tutte's conjecture \eqref{eqn_Tutteconjecture}. Indeed, as in the above proof, in view of \eqref{eqn_ps}  and the injectivity of $S\mapsto\frak{m}_S$, we have
%$$
%\frac{p_n}{c_{n+1}/2^3}\leq \frac{\left|\big\{\frak{m}\in\mathcal{C}_{n+1}\,\big|\,\text{$\Phi(\frak{m})$ has $n$ squares and is perfect}\,\big\}\right|}{c_{n+1}/2^3}.
%$$
%To estimate the numerator, we fix an imperfect patch $\frak{p}$ with $3$ boundary vertices, rooted at one of the boundary edges, and let $n_0$ be its number of edges. If $\frak{m}\in\mathcal{C}_{n+1}$ contains a copy of $\frak{p}$ in such a way that the root edge of $\frak{m}$ coincides with that of $\frak{p}$, as in Figure \ref{fig_containingimperfect}, then the squared rectangle $\Phi(\frak{m})$ is not perfect. But the number of such $\frak{m}$'s is controlled from below by the number $c_{n-n_0}$ of rooted $3$-connected maps with $n-n_0$ edges, because ...
%Therefore,
%$$
%\left|\big\{\frak{m}\in\mathcal{C}_{n+1}\,\big|\,\text{$\Phi(\frak{m})$ has $n$ squares and is perfect}\,\big\}\right|\leq \frac{c_{n+1}-c_{n-n_0}}{c_{n+1}/2^3}
%$$
%\end{remark}

\section{Further questions}\label{sec_open}
In view of Tutte's conjecture and Theorem \ref{thm_intro}, a natural question is:
\begin{quote}
	\textbf{Question 1.} \emph{What is the exact asymptotics of $p_n$? In particular, does $p_n$ grow exponentially (i.e, is there $1<a<4$ such that $p_n>a^n$)?}
\end{quote}

Experiments seem to suggest that even the much smaller number of simple perfect squared \emph{squares} grows exponentially (see \cite{AndersonSquaringNet}), but we do not know of any theoretical support for this. A perhaps more tractable problem is to consider $3$-connected rooted planar maps which give rise to perfect squared rectangles:
\begin{quote}
	\textbf{Question 2.} \emph{What is the exact asymptotics of 
	$$
	\widetilde{p}_n:=\big|\big\{\frak{m}\in\mathcal{C}_{n+1}\,\big|\,\text{$\nabla h_\frak{m}$ takes distinct values at all the oriented edges of $\frak{m}$}\big\}\big| ?
	$$
	In particular, does $\widetilde{p}_n$ grow exponentially?}
\end{quote}

The two questions are largely equivalent if the following fundamental conjecture (posed as \cite[\S 6 Question (9)]{AddarioBerryLeavitt2016} by Addario-Berry and Leavitt) holds. Indeed, this conjecture signifies that the bijective portion of the correspondence between $3$-connected maps and simple squared rectangles (i.e., the hatched region in Figure \ref{fig_schematic}, with respect to the dark-shaded region) asymptotically dominates.

\begin{quote}
	\textbf{Conjecture 1.} \emph{For a uniformly random element $\ve{\frak{m}}$ of the set $\mathcal{C}_n$ of $3$-connected rooted planar maps with $n$ edges, does the probability that the squared rectangle $\Phi(\ve{\frak{m}})$ is non-crossing (or equivalently, the probability that $\ve{\frak{m}}$ satisfies neither \ref{item_crossingA} nor \ref{item_crossingB} in Proposition \ref{prop_crossing}) tends to $1$ as $n\to \infty$?}
\end{quote}

The proof of Theorem \ref{thm_intro} essentially says that, because of the existence of imperfect patches, $\Phi(\ve{\frak{m}})$ has a probability of $O(\alpha^n)$, $\alpha<1$ to be perfect. One is tempted to try the same strategy to estimate the non-crossing probability of $\Phi(\ve{\frak{m}})$, but this does not work  because the following consequence of Tutte's barycentric embedding theorem \cite{Tutte1963HowToDrawGraph} implies that there is no ``crossing patch'' (i.e., $3$-connected disk map $\frak{p}$ such that for any $h:\V{\frak{p}}\to\R$ that is harmonic on $\V{\frak{p}}\setminus\pa\V{\frak{p}}$, either $h$ has the same value at two vertices incident to the same face, or the harmonic dual of $h$ has the same value at two faces incident to the same vertex) to play the same role as imperfect patches:

\begin{proposition}
There does not exist a $3$-connected disk map $\frak{p}$ with distinct vertices $u,v\in\V{\frak{p}}$ such that for any vertex function $h:\V{\frak{p}}\to\R$ which is harmonic on $\V{\frak{p}}\setminus\pa\V{\frak{p}}$, we have $h(u)=h(v)$.
\end{proposition}
\begin{proof}
Let $\frak{p}$ be a $3$-connected disk map and $u,v\in\V{\frak{p}}$ be distinct vertices.
Tutte's barycentric embedding theorem  guarantees that if $h_1,h_2:\V{\frak{p}}\to\R$ are both harmonic on $\V{\frak{p}}\setminus\pa\V{\frak{p}}$ and $(h_1,h_2):\V{\frak{p}}\to\R^2$ identifies the boundary vertices $\pa\V{\frak{p}}$ with the vertices of a strictly convex polygon in $\R^2$, in an order-preserving way, then $(h_1,h_2)$ induces a straight-line embedding of $\frak{p}$ into $\R^2$; in particular, $(h_1(u),h_2(u))\neq (h_1(v),h_2(v))$. The required statement follows.
\end{proof}

Finally, the following conjecture, unrelated to the problems above, arises from the proof of Theorem \ref{thm_intro}:
\begin{quote}
	\textbf{Conjecture 2.}  For any $m>0$, there exists a $3$-connected disk map $\frak{p}$ containing distinct oriented edges $\vec{e}_1,\cdots,\vec{e}_m\in\OE{\!\frak{p}}$ such that for any $h:\V{\frak{p}}\to\R$ which is harmonic on $\V{\frak{p}}\setminus\pa\V{\frak{p}}$, we have $\nabla h(\vec{e}_1)=\cdots=\nabla h(\vec{e}_m)$.
\end{quote}
If this holds, Theorem \ref{thm_intro} can be strengthened to the statement that for any given $m>0$, the number of simple squared rectangles of order $n$ without $m$ equal-sized squares is  $O(\rho^n)$ with $\rho<4$.

\bibliographystyle{plain} \bibliography{squaring}
\end{document}